\documentclass[11pt,a4paper]{article}
\usepackage[utf8]{inputenc}
\usepackage{graphicx,verbatim,array,multicol,courier}
\usepackage{amsmath,amssymb,amsthm,mathrsfs, mathtools}
\usepackage{color, graphics, graphicx, siunitx}
\usepackage{amsfonts, dsfont, bm}
\usepackage{natbib} 
\usepackage{geometry}
\usepackage{enumitem,float}
\usepackage{lscape}
\usepackage{xr-hyper}
\usepackage[bookmarks,colorlinks]{hyperref}
\usepackage[dvipsnames]{xcolor}
\usepackage{tabularx}
\usepackage[toc,title,page]{appendix}
\usepackage{siunitx}
\usepackage[labelformat=simple]{subfig}
\usepackage[linesnumbered,ruled,vlined]{algorithm2e}
\usepackage{booktabs} 
\usepackage{bbm}
\usepackage{placeins}

\newlist{inparaenum}{enumerate}{2}
\setlist[inparaenum,1]{label=(\alph*)}
\setlist[inparaenum,2]{label=(\roman{inparaenumi}\emph{\alph*})}

\makeatletter
\def\adl@drawiv#1#2#3{%
        \hskip.5\tabcolsep
        \xleaders#3{#2.5\@tempdimb #1{1}#2.5\@tempdimb}%
                #2\z@ plus1fil minus1fil\relax
        \hskip.5\tabcolsep}
\newcommand{\cdashlinelr}[1]{%
  \noalign{\vskip\aboverulesep
           \global\let\@dashdrawstore\adl@draw
           \global\let\adl@draw\adl@drawiv}
  \cdashline{#1}
  \noalign{\global\let\adl@draw\@dashdrawstore
           \vskip\belowrulesep}}
\makeatother

\numberwithin{equation}{section}
\theoremstyle{definition}
\newtheorem{defi}{Definition}[section]
\newtheorem{cond}[defi]{Condition}
\theoremstyle{plain}
\newtheorem{theo}[defi]{Theorem}
\newtheorem{prop}[defi]{Proposition}
\newtheorem{lem}[defi]{Lemma}
\newtheorem{cor}[defi]{Corollary}

\theoremstyle{definition}

\theoremstyle{definition}

\theoremstyle{remark}
\newtheorem{rem}[defi]{Remark}

\theoremstyle{remark}
\newtheorem{ex}[defi]{Example}

\newcommand{\diff}{\mathrm{d}}

\newcommand{\ind}{\mathds{1}} 

\definecolor{navy}{rgb}{0,0,0.502}
\definecolor{brown}{rgb}{0.59, 0.29, 0.0}
\def\indic{\mathds{1}}

\hypersetup{colorlinks,%
	citecolor=blue,%
	filecolor=green,%
	linkcolor=red,%
	urlcolor=violet,%
}

\newcommand{\lik}{{\mathscr{L}}}

\newcommand{\sbf}{\mathcal{H}}
\newcommand{\difQ}{{\mathscr{D}}}
\newcommand{\TQP}{{\mathcal{Q}}}
\newcommand{\Gauss}{{\mathcal{N}}}

\newcommand{\Real}{\mathbb{R}}

\newcommand{\Prob}{\mathbb{P}}
\newcommand{\Expect}{\mathbb{E}}

\newcommand{\bfxi}{{\boldsymbol{\xi}}}
\newcommand{\bfvartheta}{{\boldsymbol{\vartheta}}}

\newcommand{\bfmu}{{\boldsymbol{\mu}}}
\newcommand{\bfbeta}{{\boldsymbol{\beta}}}

\newcommand{\bfSigma}{{\boldsymbol{\Sigma}}}

\newcommand{\bfC}{{\boldsymbol{C}}}

\newcommand{\bfA}{{\boldsymbol{A}}}

\newcommand{\bfX}{{\boldsymbol{X}}}
\newcommand{\bfY}{{\boldsymbol{Y}}}
\newcommand{\bfM}{{\boldsymbol{M}}}

\newcommand{\bfH}{{\boldsymbol{H}}}

\newcommand{\bfZ}{{\boldsymbol{Z}}}

\newcommand{\bfW}{{\boldsymbol{W}}}

\newcommand{\bfI}{{\boldsymbol{I}}}

\newcommand{\bfx}{{\boldsymbol{x}}}

\newcommand{\bfv}{{\boldsymbol{v}}}
\newcommand{\bfu}{{\boldsymbol{u}}}
\newcommand{\bfw}{{\boldsymbol{w}}}

\newcommand{\bfzero}{{\boldsymbol{0}}}

\newcommand{\transpose}{\text{T}}

\newcommand{\ess}{k_n}

\newcommand{\domX}{\boldsymbol{\mathcal{X}}}

\DeclareMathOperator*{\argmax}{arg\,max}

\definecolor{reviewviolet}{RGB}{112,48,160}

\newcommand{\david}[1]{{\color{blue}#1}}
\begingroup
\renewcommand{\david}[1]{#1}
\endgroup
\title{Tail-based treatment effects under general domains of attraction: an integrated asymptotic framework}
\author{David L. Carl, Simone A. Padoan and Stefano Rizzelli}
\begin{document}
\maketitle
\begin{abstract}
Causal inference for rare outcomes requires both adjustment for confounding and extrapolation beyond observed data. We develop a unified peaks-over-threshold framework for extremal quantile treatment effects under unconfoundedness and general maximum domains of attraction. Our central contribution is a uniform Gaussian approximation for the inverse-propensity-score weighted tail quantile process with estimated propensity scores. This allows a unified asymptotic analysis of likelihood, probability-weighted-moment and moment-based inference for extreme quantiles and their treatment contrasts, including finite-endpoint differences.  The main objective is infer a future outcome that is more extreme than those observed so far, which is intrinsically predictive in nature. We then focus on the Bayesian paradigm a developed the asymptotic theory for the posterior of extremal quantile treatment effects, yielding credible intervals with nominal frequentist coverage when asymptotic bias vanishes. To assess tail treatment effects beyond a single quantile level, we introduce a Wasserstein-based inferential framework for the comparisons of posterior predictive potential-outcome distributions, extending inference to the entire upper tail. Simulations across short-, light- and heavy-tailed distributions illustrate the finite-sample performance of the proposed procedures.
\end{abstract}
\section{Introduction}

\subsection{Causal tail-risk inference: challenges and existing methods}

Since the seminal developments of the potential-outcomes framework
\citep{neyman1990,rubin1974} and propensity-score identification under selection on observables
\citep{rosenbaum1983}, a broad literature has developed methods for average,
distributional, and quantile treatment effects based on covariate adjustment,
inverse-probability weighting, and semiparametric efficiency theory; see, among others,
\cite{hirano2003}, \cite{imbens2004}, and \cite{firpo2007}. Quantile treatment effects
provide a natural way to characterize distributional heterogeneity, but most of the
existing theory treats the quantile level $\tau$ as fixed and bounded away from zero
and one. Yet many empirical questions are inherently about tail risks, including the
effects of public policies on very low birth weight \citep{bakolis2016}, health-insurance coverage on catastrophic
out-of-pocket expenditures \citep{baicker2013}, and environmental regulation on high
levels of air pollution \citep{li2020}. In such settings, the outcomes of interest become
increasingly rare. We capture this feature by allowing the quantile-level $\tau_n$ to increase with the sample size $n$ so that the corresponding quantile approaches the upper endpoint of the distribution. 

This paper studies inference on the Extremal Quantile Treatment Effects (EQTE)
\begin{equation}\label{eq:EQTE}
 \difQ_{Q}(\tau_n)
    =
    Q_{1}(\tau_n)-Q_{0}(\tau_n),
    \qquad
    n(1-\tau_n)=O(1),
\end{equation}
where $Q_d$ denotes the marginal quantile function of the potential outcome
$Y^{(d)}$, $d=0,1$. Under unconfoundedness and overlap, this unconditional causal parameter is identified from the observed data, but its estimation involves two distinct problems. The first is
the missing-counterfactual problem:  only one potential outcome is observed for each
unit, and neither the treated nor the untreated sample is generally representative of the target population,
so both must be reweighted to recover its marginal outcome distributions. The second is the tail-extrapolation problem: the quantile of interest may lie beyond the range directly supported by the empirical
distribution, requiring extrapolation from an intermediate tail region toward a more
extreme one.

Extreme-Value Theory (EVT) provides a natural framework for addressing the
tail-extrapolation problem. Under the Maximum Domain of Attraction (MDA) condition,
suitably normalized exceedances over high thresholds converge to a generalized Pareto
(GP) distribution \citep[e.g.][]{haan1974,haan2006}. This result underlies the
Peaks-Over-Threshold (POT) approach, the standard EVT methodology for extrapolating
extreme quantiles beyond the range directly supported by the data
\citep{davison1990}. Despite its broad empirical success, however, the asymptotic
theory underlying POT inference is technically demanding. The difficulty stems from
three main features: the GP model is only asymptotically valid and is therefore
misspecified at any fixed sample size; its support depends on the shape parameter,
making the model irregular \citep{smith1985,drees2004}; and its scale parameter,
rather than being fixed, depends on both the threshold and the sample size through
$a_d(n/\ess)$. Nevertheless, a substantial asymptotic theory for EVT-based inference
in non-causal settings has been developed over the past decades; see
\cite{drees2004}, \citet[][Chs.~3--4]{haan2006}, \cite{dombry2015},
\cite{dombry2019}, \cite{dombry2025}, and \cite{carl2025a}.

For EQTE under unconfoundedness, a seminal contribution
is \cite{zhang2018}. Their theory is developed under the general MDA condition and
covers both standard and tail quantiles, but not through the POT extrapolation
scheme considered here. In the latter, an extreme quantile $Q_d(\tau_n)$ with
$n(1-\tau_n)=O(1)$ is estimated from an intermediate quantile
$Q_d(1-k_n/n)$, where $k_n\to\infty$ and $k_n/n\to0$. This distinction matters
precisely when the target quantile lies beyond the empirical range used to estimate
the tail.
A more direct EVT approach is provided by \cite{deuber2024}, who develop a causal
Hill-type estimator for EQTE under unconfoundedness and
allow genuine tail extrapolation. Their theory, however,
is restricted to heavy-tailed potential outcomes and therefore excludes light- and
short-tailed distributions, which naturally arise with rapidly decaying or bounded
outcomes. Related developments consider different causal settings for heavy-tailed potential outcomes: \cite{huang2024}
study extreme treatment effects with continuous treatments, \cite{Sasaki2025} extreme
quantile treatment effects under endogeneity, and \cite{sasakiWang2024} extreme
quantiles in changes-in-changes designs.

From a Bayesian perspective, causal inference under unconfoundedness has developed
along several lines, from the early formulation of \cite{rubin1978} to propensity-score
methods \citep{mccandless2009,zigler2016}, inverse-probability and marginal-structural
approaches \citep{saarela2015,saarela2016}, and semiparametric doubly robust procedures
\citep{luo2023}. For quantile treatment effects, \cite{xu2018} develop a Bayesian
nonparametric approach based on BART propensity scores and Dirichlet-process-mixture
models for the potential-outcome distributions. These contributions provide Bayesian
tools for mean, heterogeneous, marginal-structural, and non-extreme quantile effects,
but do not address EQTE as in \eqref{eq:EQTE}. To the
best of our knowledge, no Bayesian inferential theory is  available for this
problem.

%
%
\subsection{Main contributions}
%
%

We develop a unified POT-based framework for inference on tail treatment effects under the general MDA. Its foundation is a limit theory for the Inverse-Propensity-Score Weighted Tail Quantile Process (IPWTQP), which connects causal adjustment and tail extrapolation and supports both frequentist and Bayesian inference.

Our first contribution (Section~\ref{sec:TQP}) is a uniform Gaussian approximation for the IPWTQP. The analysis jointly accommodates counterfactual identification, estimated propensity scores, random intermediate thresholds, and second-order tail approximation errors. Under primitive conditions on the potential-outcome tails and propensity-score estimators, Theorem~\ref{theo:conv_tail_quant_process} reveals a simple structure: causal reweighting preserves the form of the classical Gaussian limit, with its additional uncertainty captured by treatment-specific covariance inflation factors. This result provides a common foundation for studying a broad class of causal tail estimators.

Our second contribution (Section~\ref{sec:freq_asymp}) transfers the previous results into a general frequentist theory for POT-based causal tail inference, covering the well known GP estimators based on Maximum Likelihood (ML),
Probability-Weighted Moments (PWM), and the Method of Moments (MM). The resulting Gaussian limits support inference on extreme quantiles and their treatment contrasts in \eqref{eq:EQTE}, extending POT-based causal inference across heavy-, light-, and short-tailed potential-outcome distributions.

The problem of extrapolating a future outcome that is more extreme than those observed so far is intrinsically predictive in nature. 
Our third contribution (Section~\ref{sec:bayes_asymp}) is a Bayesian theory for causal tail inference. Under prior and likelihood regularity conditions, we establish posterior contraction rates and a Bernstein--von Mises theorem for inverse-propensity-score weighted GP-pseudo-posteriors, calibrated to account for the additional uncertainty induced by causal weighting.  Corollary~\ref{cor:bayes_EQTE} extends these results to extreme quantiles treatment effects, including asymptotically valid credible intervals under the stated bias conditions. 
To complement this approach whose conclusions 
depend on a particular quantile level,  we recasts the comparison into a genuine predictive approach, where the entire predictive distributions of future extreme outcomes under the two treatments are compared.
We propose two Wasserstein-based test statistics for testing tail equivalence between the tail predictive distributions under the two treatments, allowing treatment comparisons that do not depend on a single quantile level. To the best of our knowledge, these results provide the first asymptotic Bayesian framework for tail treatment effects. Furthermore, our tests extend beyond treatment effects. Complementing existing procedures for extreme-quantile homogeneity and proportional-tail models \citep{daouia2024pooling,einmahl2022spatial}, we provide for the first time a unified approach to tail equivalence across heavy-, light-, and short-tailed distributions. The procedure accommodates shifts that preserve tail equivalence while detecting location and endpoint differences that violate it, achieving asymptotic validity and consistency against fixed alternatives under the stated conditions.

%
%
%
\subsection{Article organization}
%
%
%
Section~\ref{sec:stat_fram} introduces the potential-outcomes framework, the causal
assumptions, the MDA conditions, and the POT approximation underlying
the proposed estimators. Section~\ref{sec:TQP} develops the IPWTQP and proves its weak convergence.
Section~\ref{sec:freq_asymp} derives frequentist asymptotic theory for GP-parameters,
extreme-quantile, and EQTE estimators.
Section~\ref{sec:bayes_asymp} constructs the Bayesian pseudo-posterior and establishes
contraction rates, Bernstein-von Mises results, and credible-interval coverage for the
GP-parameters, extreme quantiles treatment effects and introduces the Wasserstein-based test statistic for tail equivalence testing. Sections~\ref{sec:sim_study} and \ref{sec:application} show by a 
simulation study and a real data analysis the performance and the utility of the proposed methodology. All proofs, auxiliary results, computational details, and additional simulation material are provided in the Supplement.

%
%
%
\section{Statistical framework} \label{sec:stat_fram}
%
%
%
The potential outcome framework is specified by the binary treatment variable $D \in \{0, 1 \}$, the potential outcome variables $Y^{(d)} \in \Real$ with  $d \in \{0, 1\}$ and  confounder variables $\bfX \in \domX$, where $\domX \subset \Real^{p}$, with $p \geq 1$ \citep{neyman1990,rubin1974}. 
The treatment $D$ and covariates $\bfX$ are observable, together with the realized outcome $Y = Y^{(1)}\ind(D=1)+Y^{(0)}\ind(D=0)$; the other potential outcome is unobservable.
In the remainder of the article we use the notation $\dot{x}$ to indicate the true quantity, whether it is a parameter, a distribution, etc.
For $d = 0, 1$, let $\dot{F}_{d}$, $\dot{\overline{F}}_{d}$ and $\dot{x}_d^\star$  denote the marginal distribution function of $Y^{(d)}$, its survival function and the right-end point, and let $\dot{Q}_{d} (\tau) = \inf (y : \dot{F}_{d} (y) \geq \tau )$ be the associated left-continuous inverse. Note that $\dot{x}_0^\star$ and $\dot{x}_1^\star$ need not be equal.

Next conditions are standard in the potential outcomes framework.
\begin{cond} \label{cond:causalframework}
 \hfill
 \begin{inparaenum}
 \item \label{cond_iid} $(Y_i, D_i, \bfX_i)$, $i = 1,\ldots,n$, are independent copies of $(Y, D, \bfX)$;
 \item \label{cond_unconfoundedness} Conditioning on $\bfX$, the potential outcomes $(Y^{(0)}, Y^{(1)})$ are independent of the treatment assignment $D$,  namely  $\Prob (D = 1, (Y^{(0)}, Y^{(1)}) \in B \mid \bfX ) = \Prob ( (Y^{(0)}, Y^{(1)}) \in B \mid \bfX ) \Prob (D = 1 \mid \bf X)$, for measurable sets $B \subset \Real^2$;
 \item \label{cond_continuity} $\dot{F}_{0}$ and $\dot{F}_{1}$ are continuous.
\item \label{cond_boundedness} There exists $\varepsilon_0 > 0$ such that, for all $\bfx \in \domX$, $\varepsilon_0 \leq \Prob (D = 1 \mid \bfx) \leq 1 - \varepsilon_0$;
\end{inparaenum}
\end{cond}
Condition \ref{cond:causalframework}\ref{cond_iid} is the basic assumption that goes back to \citep{rubin1974, holland1986}.
Condition \ref{cond:causalframework}\ref{cond_unconfoundedness}  states that the potential outcomes carry no additional information about who receives the treatment, conditionally on the covariates $\bfX$. Condition \ref{cond:causalframework}\ref{cond_continuity} imposes that the potential outcome distributions are continuous and this is standard in quantile treatment effect estimation \citep{firpo2007,zhang2018,deuber2024}.
Condition \ref{cond:causalframework}\ref{cond_boundedness} ensures that the propensity score is a probability strictly bounded away from zero and one to receive the treatment, no matter the value of $\bfX$. 
Conditions \ref{cond:causalframework}\ref{cond_unconfoundedness} and \ref{cond:causalframework}\ref{cond_boundedness} imply strong ignorability in the sense of \cite{rosenbaum1983} and ensure  identifiability of treatment effects \citep{imbens2004}. 

\begin{rem}
Condition \ref{cond:causalframework}\ref{cond_boundedness} strengthens the overlap assumption underlying strong ignorability by requiring the inverse-propensity-score weights, \(1/\Prob(D=d\mid\mathbf{X})\), to be uniformly bounded. This condition rules out the presence of extreme weights and facilitates the asymptotic analysis; see \citet{crump2009} for a discussion of the implications of limited overlap. For inference on average and non-extreme quantile treatment effects under weaker overlap assumptions, see for example \citet{Ma2020}, \citet{heiler2021}, and \citet{avellamedina2026}.
\end{rem}

Our approach for the inference on the EQTE in \eqref{eq:EQTE} relies on the POT method. We assume that the potential outcome distributions $\dot{F}_d$, $d=0,1$, belong to the MDA \citep[Chapter~1.2]{haan2006}. We recall that the classical MDA condition  can be equivalently formulated by the following tail quantile condition \citep[Corollary~1.1.10]{haan2006}, that is, there exist positive scaling functions $\dot{a}_d$ such that, for every $x>0$,
\begin{equation}\label{eq:def_FOC}
\lim_{t\to\infty}
\frac{\dot{b}_d(tx)-\dot{b}_d(t)}
     {\dot{a}_d(t)}
=D_{\dot{\gamma}_d}(x):=
\int_1^x u^{\dot{\gamma}_d-1}\,\diff u,
\end{equation}
where $\dot{b}_d(t):=\dot{Q}_d(1-1/t)$, for any $t>1$, is known as the tail-quantile function, and $\dot{\gamma}_d\in\Real$ is the extreme value index. Note that $D_0(x)=\log x$ for $\dot{\gamma}_d=0$ and  $D_{\dot{\gamma}_d}(\infty)=-1/\dot{\gamma}_d$, for $\dot{\gamma}_d<0$.
Condition \eqref{eq:def_FOC} is known as the first-order condition.
A consequence of \eqref{eq:def_FOC} is that the conditional distribution of suitably normalized threshold exceedances converges to the GP distribution \citep[e.g.,][Theorem~1.2.5]{haan1974,haan2006}. Specifically, for $z\geq0$
\begin{equation}\label{eq:conv_GP}
\lim_{t\rightarrow\infty}
\Prob\!\left(
\frac{Y^{(d)}-\dot{b}_d(t)}
     {\dot{a}_d(t)}
\leq z
\;\middle|\;
Y^{(d)}>\dot{b}_d(t)
\right)
=
H_{\dot{\gamma}_d}(z)
:=
1-(1+\dot{\gamma}_d z)^{-1/\dot{\gamma}_d},
\end{equation}
provided that $1+\dot\gamma_d z>0$. The case $\dot\gamma_d=0$ reads $H_0(z)=1-e^{-z}$. For $\bfvartheta=(\gamma,\sigma)^\top$, write $H_{\bfvartheta}(z)=H_\gamma(z/\sigma)$.  The extreme value index $\dot{\gamma}_d$ controls the tail weight of $H_{\dot{\gamma}_d}$: $\dot{\gamma}_d>0$ corresponds to heavy-tails, $\dot{\gamma}_d=0$ to light-tails with exponential-type decay, and $\dot{\gamma}_d<0$ to short-tails with a finite upper endpoint.

Now, let $1-\ess/n$ and  $\tau_n$ define an intermediate and extreme  quantile level, respectively, satisfying the large sample condition
$k_n\to\infty$ as $n\to\infty$ with $k_n=o(n)$ and $\tau_n\to 1$ as $n\to\infty$ and such that $n(1-\tau_n)\to c\in[0,\infty]$. In the sequel, for brevity we write $t_n=n/\ess$ and $x_n=\ess/(n(1-\tau_n))$, so that $t_n,x_n\to\infty$ as $n\to\infty$.
For $d=0,1$, the POT approximation motivates the following extrapolation formula
%
\begin{equation}\label{eq:stand_quantile}
\dot{Q}_{d} (\tau_{n}) \approx  \widetilde{Q}_{d,n} (\tau_{n}) := \dot{b}_{d} (t_n) + \dot{a}_{d} (t_n) \frac{x_n^{\dot{\gamma}_{d}} - 1}{\dot{\gamma}_{d}}.
\end{equation}
Consequently, the EQTE in \eqref{eq:EQTE} can be approximated for large samples as
\begin{equation*}
\difQ_{Q}(\tau_n) \approx \widetilde{Q}_{1,n} (\tau_{n}) - \widetilde{Q}_{0,n} (\tau_{n}).
\end{equation*}

Note that threshold exceedances are only asymptotically GP-distributed. Consequently, for any fixed $n$, the GP model is misspecified, and any inferential procedure based on it requires careful control of the approximation error induced by this misspecification. A standard tool in EVT for controlling this error is the second-order condition (SOC,  \citealp[Ch. 2]{haan2006}). 
\begin{cond}\label{cond:soc}
For $d = 0, 1$ assume that:
\begin{inparaenum}
\item \label{en_sec_order_1} There exist a positive function $\dot{a}_{d} (\cdot)$ and a positive or
negative function $\dot{A}_{d}$ satisfying $\dot{A}_{d} (t)\to 0$ as $t\to\infty$ and a second-order parameter $\dot{\rho}_{d}\leq 0$, such that for all $x>0$
$$
\lim_{t\to \infty}\frac{\frac{\dot{b}_{d} (t x)-\dot{b}_{d}(t)}{\dot{a}_{d}(t)}-D_{\dot{\gamma}}(x)}{\dot{A}_{d}(t)}
=\sbf_{\dot{\gamma}_{d},\dot{\rho}_{d}}(x):=\int_1^{x}v^{\dot{\gamma}_{d}-1}\int_{1}^v u^{\dot{\rho}_{d}-1}\diff u \diff v;
$$
\item \label{en_sec_order_bias} $\sqrt{\ess}\dot{A}_{d}(n / \ess)\to \dot{\lambda}_{d} \in\Real$ as $n \to \infty$.
\end{inparaenum}
\end{cond}
%

Condition \ref{cond:soc}\ref{en_sec_order_1} is the SOC, while 
Condition \ref{cond:soc}\ref{en_sec_order_bias} is a standard requirement for quantifying asymptotic bias. Together, these conditions are sufficient to derive $\sqrt{\ess}$-consistency of appropriate estimators for the GP parameters in a non-causal setting \citep{haan2006}. 
%
%
%
%
\section{The  weighted tail quantile process} \label{sec:TQP}
%
%
%
%
\subsection{Tail quantile process}\label{sec_background}
%
%
Let $Y_{n - \ess: n}^{(d)}$ and $Y_{n - \ess + 1 : n}^{(d)} \leq \dots \leq Y_{n : n}^{(d)}$, with $d=0,1$, denote the $n-\ess$th order statistic and the top $\ess$ order statistics, 
respectively, of the sample $Y_1^{(d)},\ldots, Y_n^{(d)}$. Then, the Tail Quantile Process (TQP) is defined by 
$$
(\TQP_{d, n} (t):= Y^{(d)}_{n - \lfloor \ess t \rfloor:n})_{0 \leq t \leq 1}, \quad d=0,1,
$$ 
where $\lfloor x \rfloor$ is the largest integer smaller than $x$, see \citet{drees1998, drees2003, drees2004}. The utility of the TQP is next explained. 

POT estimation of the extreme quantile in \eqref{eq:stand_quantile} proceeds by first
estimating the intermediate quantile $\dot{b}_d(t_n)$ with the order statistic
$Y_{n-\ess,n}^{(d)}$, and then estimating the GP parameters $\dot{\gamma}_{d}$ and
$\dot{a}_{d}(t_n)$ from the top $\ess$ order statistics, for $d=0,1$, using a certain procedure. Standard
procedures such as ML, MM, and PWM estimation \citep[e.g.][Ch.~6]{haan2006} can all be
written as functionals of the TQP. Next some examples.
\begin{ex}[ML Estimator \citep{drees2004}]\label{ex:mle}
Let $\bfvartheta=(\gamma,\sigma)^\top$ and $\Theta_n$ be the shrinking neighbourhood of $\dot{\bfvartheta}$ defined in \citet{drees2004} and $\ell_{\bfvartheta}$ be the GP log-likelihood of form
$$
\ell_{\bfvartheta}(x)=-\log \sigma -(1/\gamma+1)\log (1+\gamma x/\sigma),
\qquad x\geq0,\quad 1+\gamma x/\sigma>0.
$$
In the case $\gamma=0$, it reads as $\ell_{(0,\sigma)}(x)=-\log\sigma-x/\sigma$ for $x\geq0$; outside the support the log-density is $-\infty$. For $d=0,1$, a local ML estimator $\widetilde{\bfvartheta}_{d,n}$ is defined as a local maximizer of the TQP likelihood 
\begin{equation*}
\widetilde{\lik}_{d,n}(\bfvartheta)=\int_0^1\ell_{\bfvartheta}(\TQP_{d,n}(t)-\TQP_{d,n}(1))\diff t,\qquad\bfvartheta\in\Theta_n.
\end{equation*}
\end{ex}
\begin{ex} [PWM Estimator \citep{hosking1987}] \label{ex:pwm}
Define
\begin{align*}
&P_{d, n}^{(1)}= \int_0^{1}  \left( \TQP_{d, n} \left(t \right) -  \TQP_{d, n} \left(1\right) \right)\diff t,
\\&
P_{d, n}^{(2)}= \int_0^{1} \frac{\lfloor t \ess \rfloor}{\ess} \left( \TQP_{d, n} \left(t\right) -  \TQP_{d, n} \left(1\right) \right)\diff t.
 \end{align*}
Then, for $d=0,1$, the PWM estimator is defined by the components
\begin{equation}\label{eq:pwm_gp_par}
\widetilde{\gamma}_{d, n} := \frac{P_{d,  n}^{(1)} - 4 P_{d,  n}^{(2)}}{P_{d,  n}^{(1)} - 2 P_{d,  n}^{(2)}} \quad \text{and} \quad \widetilde{\sigma}_{d, n} := \frac{2 P_{d,  n}^{(1)} P_{d,  n}^{(2)}}{P_{d,  n}^{(1)} - 2 P_{d,  n}^{(2)}} ,
    \end{equation}
\end{ex}
\begin{ex} [MM Estimator \citep{dekkers1989}] \label{ex:mom}
Define 
\begin{equation*}
M_{d, n}^{(j)} := \int_0^{1}  \left( \log \TQP_{d, n} \left(t \right) - \log \TQP_{d, n} \left(1\right)\right)^j \diff t, \quad j = 1, 2.
\end{equation*}
Then, for $d=0,1$, the MM estimator is defined by the components
\begin{equation}\label{eq:mm_gp_par}
\widetilde{\gamma}_{d, n}= M_{d,  n}^{(1)} + 1 - \frac{1}{2} \left(1 - \frac{\left( M_{d,  n}^{(1)} \right)^2}{M_{d, n}^{(2)}} \right)^{-1},\;
\widetilde{\sigma}_{d, n}= \frac{1}{2} \TQP_{d, n} \left(1\right)  M_{d,  n}^{(1)}  \left(1 - \frac{\left( M_{d,  n}^{(1)} \right)^2}{M_{d, n}^{(2)}} \right)^{-1}.
\end{equation}
\end{ex}
\begin{ex} [Hill Estimator \citep{hill1975}] \label{ex:hill}
In the special case that $\gamma_d>0$, for $d=0,1$, the Hill estimator is defined as $\widetilde{\gamma}_{d, n}= M_{d,  n}^{(1)}$, where $M_{d,  n}^{(1)}$ is given in Example \ref{ex:mom}.
\end{ex}
A key advantage of the TQP representation is that the asymptotic theory of a broad class of estimators can be obtained from the asymptotic behavior of the process itself. Establishing such a process-level theory, however, is technically nontrivial. 

We now introduce the IPWTQP, which serves as the main building block for the frequentist and Bayesian inference on the EQTE \(\difQ_Q(\tau_n)\) developed in the subsequent sections. We then establish its asymptotic properties. To introduce the IPWTQP we first discuss two preliminary steps. 

First, under Condition~\ref{cond:causalframework}, inverse-propensity-score weighting
recovers the marginal distribution of the potential outcome:
\begin{equation*}
\mathbb{E}\left(W_i^{(d)} \ind(Y_i \leq \cdot)\right)
=
\Prob\left(Y^{(d)} \leq \cdot\right),
\qquad
W_i^{(d)}=
\frac{\ind(D_i=d)}{\Prob(D_i=d\mid\bfX_i)}.
\end{equation*}
The same identity does not generally hold with weights based on the marginal treatment
probability $\Prob(D=d)$, because the units observed under treatment $d$ need not be representative of the target population in terms of their covariates. The propensity score corrects for this selection and restores the marginal potential outcome distribution.
Second, the propensity scores $\Prob(D_i=d\mid\bfX_i)$ are unknown and must be estimated. Let $\widehat\pi_{d,n}(\bfX_i)$ be estimators taking values in $(0,1)$, and define the estimated weights by $\widehat{W}_{i,n}^{(d)}=\ind (D_i = d)/\widehat{\pi}_{d, n} (\bfX_i)$,  for $1 \leq i \leq n$.

According to the inverse-probability weighting principle of \cite{horvitz1952},
let $(\widehat{\mathcal{Q}}_{d, n} (t))_{0\leq t \leq 1}$ be the IPWTQP defined by 
$$
\widehat{\mathcal{Q}}_{d, n} (t) := \inf \left(y: \frac{1}{n} \sum_{i = 1}^{n} \widehat{W}_{i,n}^{(d)} \ind (Y_i > y) \leq 1 - t\right),
$$
and correspondingly its standardized version $(\mathcal{Y}_{d, n} (t))_{0\leq t \leq 1}$  is defined by
\begin{equation*}
\mathcal{Y}_{d, n} (t) := 
\sqrt{\ess} \left( \frac{\widehat{\mathcal{Q}}_{d, n}(1 - t / t_n) - \widehat{\mathcal{Q}}_{d, n} (1 - t_n^{-1})}{\dot{a}_{d} (t_n)} - \frac{t^{-\dot{\gamma}_{d}} - 1}{\dot{\gamma}_{d}} \right)
\end{equation*}
\begin{theo}\label{theo:conv_tail_quant_process}
Assume Conditions \ref{cond:causalframework} and \ref{cond:soc}. For $d=0,1$, suppose that
\begin{align}
\sqrt{\ess}\max_{1\leq i\leq n}|\widehat\pi_{d,n}(\bfX_i)-\Prob(D_i=d\mid\bfX_i)|&=o_{\Prob}(1),\label{eq:cons_propensity_scores}\\
\lim_{s\to\infty}s\Expect\left(\frac{\Prob(Y^{(d)}>\dot Q_d(1-1/s)\mid\bfX)}{\Prob(D=d\mid\bfX)}\right)&=\dot r_d\in(0,\infty).\label{cond:Rexistence}
\end{align}
Set $\dot{m}_d(\varepsilon)=\max(\dot\gamma_d+1/2,0)+\varepsilon$. 
For every $\varepsilon>0$, there is a joint coupling with Gaussian processes $\mathscr{W}_{0,n}$ and $\mathscr{W}_{1,n}$, independent for each $n$, such that
\begin{align}
\sup_{0<t\leq1}t^{\dot{m}_d(\varepsilon)}\left|\mathcal Y_{d,n}(t)-(\mathscr{W}_{d,n}(1)-t^{-\dot\gamma_d-1}\mathscr{W}_{d,n}(t))-\dot\lambda_d\sbf_{\dot\gamma_d,\dot\rho_d}(1/t)\right|&=o_{\Prob}(1).\label{eq:convTQPB}
\end{align}
The processes have mean zero and covariance $\Expect\{\mathscr{W}_{d,n}(t_1)\mathscr{W}_{d,n}(t_2)\}=\dot r_d\min(t_1,t_2)$. The bias function $\sbf_{\dot{\gamma}_d,\dot{\rho}_d}$ and coefficient $\dot\lambda_d$ are those in Condition \ref{cond:soc}; expressions at $\dot\gamma_d=0$ are interpreted by continuity.
\end{theo}

Assumption \eqref{eq:cons_propensity_scores} accommodates a broad range of propensity-score specifications, as the following examples illustrate.
\begin{ex} [Parametric models]
Suppose that the propensity score is defined by the parametric model $\Prob (D=1 \mid \bfx) = \pi_{1, \dot{\bfbeta}} (\bfx)$, where $\bfbeta \mapsto \pi_{1, \bfbeta} (\bfx)$ is twice continuously differentiable in a neighborhood of the true value $\dot{\bfbeta}$, for all $\bfx \in \domX \subset \Real^{q}$, $q \geq 1$.
Assume that there is a $\varepsilon_n > 0$ satisfying $ \varepsilon_n = o(1)$, $\sqrt{n} \varepsilon_n \rightarrow \infty$ as $n \rightarrow \infty$ and:
 \begin{inparaenum}
\item \label{cond_paramA} 
$\max_{1 \leq i \leq n}  \left\Vert \frac{\partial\, \pi_{1, \bfbeta} (\bfX_i)}{\partial \bfbeta} \vert_{\bfbeta = \dot{\bfbeta}}\right\Vert = o_{\Prob}\left(\sqrt{t_n}\right)$;
\item \label{cond_paramB} $\max_{1 \leq i \leq n} \sup_{\bfbeta \ : \ \Vert \bfbeta - \dot{\bfbeta} \Vert \leq \varepsilon_n}  \left\Vert \frac{\partial^2 \, \pi_{1, \bfbeta} (\bfX_i)}{\partial \bfbeta \partial \bfbeta^\top}\right\Vert  = o_{\Prob}\left(t_n\right)$.
\end{inparaenum}
Then assumption \eqref{eq:cons_propensity_scores} is satisfied for $\pi_{1, \widehat{\bfbeta}_n} (\bfX_i)$, 
where $\widehat{\bfbeta}_n$ is a $\sqrt{n}$-consistent estimator of $\dot{\bfbeta}$.
Specific examples are the logistic regression, $\pi_{1,\dot{\bfbeta}}(\bfx)=(1+\exp(-\bfx^\top\dot{\bfbeta}))^{-1}$, and the probit regression, $\pi_{1,\dot{\bfbeta}}(\bfx)=\Phi(\bfx^\top\dot{\bfbeta})$, with $\Phi$ the standard normal distribution function) for which the conditions \ref{cond_paramA} and \ref{cond_paramB} hold whenever $\max_{1 \leq i \leq n} \Vert \bfX_i \Vert =  o_{\Prob} (\sqrt{t_n})$.
\end{ex}
\begin{ex}[Sieve estimation] \label{ex:sieve_estimation}
Suppose that Condition \ref{cond:causalframework} holds and further that
\begin{inparaenum}
 \item \label{sieve_A} $\domX \subset \Real^{q}$, $q \geq 1$, is compact;
 \item \label{sieve_B}$\bfx \rightarrow \Prob (D = 1 \mid \bfx)$ is $s$ times continuously differentiable, with $s>4q$;
 \item \label{sieve_C} The density of $\bfX$ is bounded away from zero.
 \end{inparaenum}
 Consider the estimators $\widehat{\pi}_{1, n} (\bfx) = 1 / (1 + \exp(-\bfH_{h_n} (\bfx)^\top \widehat{\bfbeta}_n ))$ and $\widehat{\pi}_{0, n} (\bfx) = 1 - \widehat{\pi}_{1, n} (\bfx)$, where
\begin{equation*}
\widehat{\bfbeta}_n := \underset{\bfbeta_n \in \Real^{h_n}}{\argmax} \sum_{i = 1}^{n} \left\{ D_i \bfH_{h_n} (\bfX_i)^{\transpose} \bfbeta_n -  \log \left(1 + \exp \left(\bfH_{h_n} (\bfX_i)^{\transpose} \bfbeta_n \right) \right)\right\},
\end{equation*}
and where $\bfH_{h_n} (\bfx) = (b_{1} (\bfx), \dots, b_{h_n} (\bfx))^{\transpose}$ and 
$b_{1} (\bfx) = 1$,  $b_{2} (\bfx) = x_1, \dots, b_{q + 1} (\bfx) = x_q$, $b_{q + 2} (\bfx) = x_1^2, \dots,$
with $x_j$ that is the $j$th element of $\bfx$. See Appendix A in \cite{hirano2003} for details. 
For $h_n \rightarrow \infty$ with $h_n = o(n^{1/4})$, as shown in Lemma G.3 in \cite{deuber2024}, based on the results of Lemma 1 and 2 in \cite{hirano2003}, we have
\begin{equation*}
\underset{\bfx \in \domX}{\sup} \vert \widehat{\pi}_{d, n} (\bfx) - \Prob(D = d \mid \bfx) \vert = \left(h_n^{3/2} / \sqrt{n} +  h_n^{1-s/(2q)} \right) O_{\Prob} (1).
\end{equation*}
Thus assumption \eqref{eq:cons_propensity_scores} holds if $ \ess h_n^{3} = o(n)$ and $\ess h_n^{2-s/q} = o(1)$. Consequently, as long as $\ess = o (n^{(s - 2q) / (s + q)})$, assumption \eqref{eq:cons_propensity_scores} can be satisfied by choosing $h_n = C n^{q / (s + q)}$ for fixed but otherwise arbitrary constant $C > 0$.
\end{ex}

The results in \cite{zhang2018} and \cite{deuber2024} hold for the specific sieve estimator of the propensity score, as in Example \ref{ex:sieve_estimation}. 
 Our results instead accommodate any propensity-score estimator satisfying the uniform rate in \eqref{eq:cons_propensity_scores} but need not lead to more restrictive conditions on $(\ess)$. 
 For instance, for polynomial sieves, the rate conditions of \cite{deuber2024} imply those in Example \ref{ex:sieve_estimation} whenever $\ess=O(n^{5/8})$. 
This bound is already enforced by negligible second-order bias when $\dot\rho_d\in(-5/6,0)$. 
Suitable choices of $h_n$ allow larger intermediate sequences, depending on smoothness, covariate dimension and the second-order rates; see Section A.1 of the Supplement.
Condition \eqref{cond:Rexistence}, 
is also satisfied by several models, as discussed by the following examples.
%
%
%
%
\begin{ex}[Heavy-tailed heteroscedastic regression model]\label{ex:het_regr}
Suppose $Y^{(d)}=\dot v_d(\bfX)+\dot w_d(\bfX)Z_d$, where $Z_d$ is independent of $\bfX$ and its distribution belongs to $\mathcal D(G_{\dot\gamma_d})$ with $\dot\gamma_d>0$. Assume that $|\dot v_d(\bfx)|\leq C$ and $0<c_1\leq\dot w_d(\bfx)\leq c_2<\infty$ uniformly over $\bfx\in\domX$. Under Condition \ref{cond:causalframework}, assumption \eqref{cond:Rexistence} holds with
\[
\dot r_d=\frac{\Expect(\dot w_d(\bfX)^{1/\dot\gamma_d}/\Prob(D=d\mid\bfX))}{\Expect(\dot w_d(\bfX)^{1/\dot\gamma_d})}.
\]
\end{ex}
\begin{ex} [Proportional tails model \citep{einmahl2016}] \label{ex:prop_tail}
Suppose there exists a measurable and bounded function $c_{d} : \domX \rightarrow [0, \infty)$ such that 
\begin{equation*}
\lim_{\tau \rightarrow 1}\sup_{\bfx \in \domX}  \left| \frac{\Prob(Y^{(d)} > \dot{Q}_{d} (\tau) \mid \bfx)}{\Prob \left( Y^{(d)} > \dot{Q}_{d} (\tau) \right)}  - c_d(\bfx)\right| = 0.
\end{equation*}
If Condition \ref{cond:causalframework} holds, then assumption \eqref{cond:Rexistence} is satisfied with 
\begin{equation*}
 \dot{r}_{d} = \mathbb{E} \left( \frac{c_{d} (\bfX)}{\Prob (D = d \mid \bfX)}\right).
 \end{equation*}
\end{ex}
\begin{ex} [Tail concentration model] \label{ex:tail_conc}
Suppose that:
\begin{inparaenum}
\item $\domX \subset \Real$ and $Q_{X}$ is quantile function of $X$;
\item $\lim_{\tau \rightarrow 1} \Prob \left(X \leq Q_{X} (u) \mid Y^{(d)} > \dot{Q}_{d} (\tau)  \right) = 0$, pointwise for all $u \in [0, 1)$;
\item $\lim_{\tau \rightarrow 1} \Prob(D = d \mid X = Q_{X} (\tau))$ exists.
\end{inparaenum}
If Condition \ref{cond:causalframework} holds, then assumption \eqref{cond:Rexistence} is satisfied with
\begin{equation*}
\dot{r}_{d} = \left( \lim_{\tau \rightarrow 1} \Prob(D = d \mid X = Q_{X} (\tau)) \right)^{-1}.
\end{equation*}
\end{ex}
%
%
%
%
%
\section{Frequentist theory} \label{sec:freq_asymp}
%
%
%
In this section, we establish a general asymptotic theory for a broad class of frequentist estimators of the EQTE under mild regularity conditions. We show that prominent procedures such as ML, PWM, Hill and MM are covered by this framework, thereby obtaining their asymptotic properties as direct consequences of the general theory.

Let $\dot{\bfxi}_d=(\dot b_d(t_n),\dot{\bfvartheta}_d^\top)^\top$, where $\dot{\bfvartheta}_d=(\dot\gamma_d,\dot a_d(t_n))^\top$, and let $\dot{\bfA}_{d,n}=\operatorname{diag}(\dot a_d(t_n),1,\dot a_d(t_n))$. Write $\widehat{\bfxi}_{d,n}=(\widehat b_{d,n}(t_n),\widehat{\bfvartheta}_{d,n}^\top)^\top$, with $\widehat\sigma_{d,n}=\widehat a_{d,n}(t_n)$, for a generic estimator.
Define
\begin{equation*}\label{eq:extrapolation_derivative}
 q_\gamma(x)=\frac{\partial D_\gamma(x)}{\partial\gamma}
 =\int_1^x u^{\gamma-1}\log u\diff u,
\end{equation*}
where $q_0(x)=(\log x)^2/2$ for $\gamma=0$  and $q_\gamma(\infty)=1/\gamma^2$ for $\gamma<0$.
Let $\widehat{b}_{d,n} (t_n)$ be an estimator of  $\dot{b}_d(t_n)$ and
\begin{equation}\label{eq:EQ_estimator}
\widehat{Q}_{d,n}(\tau_n)= \widehat{b}_{d,n} (t_n) + \widehat{a}_{d,n} (t_n) \frac{x_n^{\widehat{\gamma}_{d,n}} - 1}{\widehat{\gamma}_{d,n}}
\end{equation}
be an estimator of the extreme quantile $\dot{Q}_d(\tau_n)$, denote by $\widehat{\difQ_{Q}}(\tau_n)=\widehat{Q}_{1,n}(\tau_n)-\widehat{Q}_{0,n}(\tau_n)$ the estimator of $\difQ_{Q}(\tau_n)$.
\begin{lem} \label{lem:asymp_EQTE}
Assume that the conditions of Theorem \ref{theo:conv_tail_quant_process} are satisfied. Assume also that $\dot{\rho}_{d} < 0$ for $d=0,1$ and $\log x_n = o (\sqrt{\ess})$ if $\max (\dot{\gamma}_{0}, \dot{\gamma}_{1} ) \geq 0$.
Suppose that $\widehat{\bfxi}_{d,n}$, for $d=0,1$, is such that 
\begin{equation}\label{eq:asym_normality}
\sqrt{\ess}
\begin{pmatrix}
\dot{\bfA}_{0,n}^{-1} \left(\widehat{\bfxi}_{0,n} - \dot{\bfxi}_0 \right)\\
\dot{\bfA}_{1,n}^{-1} \left(\widehat{\bfxi}_{1,n} - \dot{\bfxi}_1 \right)
\end{pmatrix}
\overset{d}{\rightarrow}
\Gauss \left( 
\begin{pmatrix}
\dot{\bfmu}_{0}\\
\dot{\bfmu}_{1}
\end{pmatrix},
\begin{pmatrix}
\dot{\bfSigma}_{0} & \bfzero\\
\bfzero  & \dot{\bfSigma}_{1}
\end{pmatrix}
\right),
\end{equation}
 for some $\dot{\bfmu}_d \in \Real^3$ and $\dot{\bfSigma}_{d}$ a positive semidefinite $(3 \times 3)$-matrix with $\bfv_{\dot\gamma_d}^{\top}\dot{\bfSigma}_d\bfv_{\dot\gamma_d}>0$. Then, we have  
\begin{equation}\label{eq:asym_normality_diff}
\dot{w}_n^{-1}\sqrt{\ess}\left(\widehat{\difQ_{Q}}(\tau_n) - \difQ_{Q}(\tau_n) \right)\overset{d}{\rightarrow} \Gauss \left(\dot{\mu} , \dot{\psi}\right),
\end{equation}
where $\dot{w}_n= \max (\dot{w}_{0, n}, \dot{w}_{1, n})$, with $\dot{w}_{d, n} := \dot{a}_{d} (t_n) q_{\dot{\gamma}_{d}} (x_n)$, $\dot{\mu} = \min(1, \dot{c}) \dot{\delta}_{1} - \min(1, \dot{c}^{-1}) \dot{\delta}_{0}$ and where $\dot{\delta}_{d} = \bfv_{\dot{\gamma}_{d}}^\top \dot{\bfmu}_{d} - \dot{\lambda}_{d} \dot{\gamma}_{d} / (\dot{\gamma}_{d} + \dot{\rho}_{d}) \ind (\dot{\gamma}_{d} < 0)$ with $\bfv_{\dot{\gamma}_d}=(0,1,0)^\top$ if $\dot{\gamma}_d\geq 0$ or $\bfv_{\dot{\gamma}_d}=(\dot{\gamma}_d^2,1,-\dot{\gamma}_d)^\top$ if $\dot{\gamma}_d<0$, $\dot{c}=\dot{v}_1/\dot{v}_0$ if $\dot{\gamma}_0=\dot{\gamma}_1$,  and $\dot{\psi} = \min(1, \dot{c}^2) \dot{\omega}_{1} + \min(1, \dot{c}^{-2}) \dot{\omega}_{0}$ with $\dot{\omega}_{d} = \bfv_{\dot{\gamma}_{d}}^\top \dot{\bfSigma}_{d} \bfv_{\dot{\gamma}_{d}}$, $\dot{c}=0$ if $\dot{\gamma}_0>\dot{\gamma}_1$ and $\dot{c}=\infty$ if $\dot{\gamma}_0<\dot{\gamma}_1$, and where $\dot{v}_d=\lim_{t \rightarrow \infty} t^{-\dot{\gamma}_{d}} \dot{a}_{d} (t) > 0$. 
\end{lem}
The condition $\dot\rho_d<0$ ensures that the ratio of the scaling functions has a limit in $[0,\infty]$; see Lemma~C.15 in the Supplement. If both shape parameters are negative, no restriction on the rate of $\tau_n\to1$ is required, and $\tau_n=1$ is permitted. The resulting effect compares the upper endpoints of the two potential-outcome distributions. If at least one shape parameter is nonnegative, $\log x_n=o(\sqrt{\ess})$ controls the nonlinear effect of estimating the shape parameter in the extrapolation. Approximation bias is governed separately by the second-order condition and is retained in the limiting mean.

Lemma \ref{lem:asymp_EQTE} provides the foundation for constructing asymptotic confidence intervals for $\difQ_{Q}(\tau_n)$. Achieving asymptotically nominal coverage, however, requires consistent estimation of the relevant asymptotic covariances. The following result gives sufficient conditions under which such estimators can be constructed.
\begin{lem} \label{lem:asymp_cov}
Let $\dot{\bfSigma}_{d} = \bfSigma (\dot{\gamma}_{d}, \dot{r}_{d})$, $d = 0, 1$, with $\bfSigma : \Real^2 \rightarrow \Real^{3 \times 3}$, be a continuous function at $(\dot{\gamma}_{d}, \dot{r}_{d})$. 
Define $\widehat{\bfv}_{d,n}=(1,q_{\widehat\gamma_{d,n}}(x_n),D_{\widehat\gamma_{d,n}}(x_n))^\top/q_{\widehat\gamma_{d,n}}(x_n)$,
$\widehat{w}_{d, n} = \widehat{\sigma}_{d, n} q_{\widehat{\gamma}_{d, n}} (x_n)$ and $\widehat{w}_n = \max (\widehat{w}_{0, n}, \widehat{w}_{1, n})$. Then, under the conditions of Lemma \ref{lem:asymp_EQTE} we have that
\begin{align*}
\widehat{\bfSigma}_{d, n} := \bfSigma(\widehat{\gamma}_{d, n}, \widehat{r}_{d, n}), 
\quad
\widehat{\omega}_{d, n} := \widehat{\bfv}_{d,n}^{\transpose} \widehat{\bfSigma}_{d, n} \widehat{\bfv}_{d,n}
\quad
\widehat{\psi}_n := \frac{\widehat{w}_{1, n}^2}{\widehat{w}_{n}^2}  \widehat{\omega}_{1, n} +  \frac{\widehat{w}_{0, n}^2}{\widehat{w}_{n}^2}  \widehat{\omega}_{0, n}
\end{align*}
are consistent estimators of $\dot{\bfSigma}_{d}$, $\dot{\omega}_{d}$ and $\dot{\psi}$, respectively. 
Moreover, if $\dot{\bfmu}_{d} = 0$ and $\dot{\lambda}_{d} = 0$, for $d = 0, 1$, 
for which $\dot{\gamma}_{d} = \max(\dot{\gamma}_{0}, \dot{\gamma}_{1})$, 
then for any $ \alpha\in(0,1)$,
\begin{equation} \label{eq:def_wald_ci}
\lim_{n \rightarrow \infty} \Prob \left( \difQ_{Q}(\tau_n) \in \left[ \widehat{\difQ_{Q}}(\tau_n) \pm z_{1 - \alpha / 2} \max (\widehat{w}_{0, n}, \widehat{w}_{1, n})\sqrt{\widehat{\psi}_n/k_n}\right]\right) = 1 - \alpha,
\end{equation}
where $z_{1 - \alpha / 2}$ is the $(1 - \alpha / 2)$-quantile of a standard normal distribution.
\end{lem}
The following examples give estimators satisfying \eqref{eq:asym_normality}. Combined with Lemmas~\ref{lem:asymp_EQTE} and \ref{lem:asymp_cov}, they yield asymptotically valid inference under the corresponding extrapolation and bias conditions.
\begin{ex}[IPWTQP-based ML estimator]\label{ex:mle_ipw}
For $\bfvartheta\in\Theta:=(-1,\infty)\times(0,\infty)$, the IPWTQP representation of the GP log-likelihood is
\[
\mathscr L_{d,n}(\bfvartheta)=\int_0^1\ell_{\bfvartheta}(\widehat{\mathcal Q}_{d,n}(1-t/t_n)-\widehat{\mathcal Q}_{d,n}(1-t_n^{-1}))\ind\{\widehat{\mathcal Q}_{d,n}(1-t/t_n)>\widehat{\mathcal Q}_{d,n}(1-t_n^{-1})\}\diff t.
\]
and where $ \mathscr{L}_{d, n} (\bfvartheta)=-\infty$ if $\bfvartheta\notin\Theta$. Note that the indicator function on the above log-likelihood definition implies that it can be expressed as the weighted empirical average 
\begin{equation} \label{eq:alt_expr_loglik}
\mathscr{L}_{d, n} (\bfvartheta) =
    \frac{1}{\ess} \sum_{i = 1}^{n} \widehat{W}_{i,n}^{(d)}\ell_{\bfvartheta} \left(Y_i - \widehat{\mathcal{Q}}_{d, n} (1 - t_n^{-1}) \right)\ind (Y_i > \widehat{\mathcal{Q}}_{d, n} (1 - t_n^{-1})).
\end{equation} 
Inference is performed using a local maximizer $\widehat{\bfvartheta}_{d,n}$ constructed in Lemma~C.14 of the Supplement. Corollary~\ref{cor:IPWTQP_MLE} gives its asymptotic distribution and deduces that it is also the unique global maximizer, under suitable conditions.
Here and in the following examples, $\widehat b_{d,n}(t_n)=\widehat{\mathcal Q}_{d,n}(1-t_n^{-1})$, and $\widehat{\bfxi}_{d,n}=(\widehat b_{d,n}(t_n),\widehat\gamma_{d,n},\widehat\sigma_{d,n})^\top$.
\end{ex}
\begin{cor}\label{cor:IPWTQP_MLE}
Assume the conditions of Theorem~\ref{theo:conv_tail_quant_process} and $\dot\gamma_d>-1/2$ for $d=0,1$. With probability tending to one, there exist local maximizers $\widehat{\bfvartheta}_{d,n}$ of $\lik_{d,n}$ for which \eqref{eq:asym_normality} in Lemma~\ref{lem:asymp_EQTE} holds with
$\dot{\bfmu}_{d}=\dot\lambda_d\bfmu_{d,0}^{(\mathrm{ML})}$, where $\bfmu_{d,0}^{(\mathrm{ML})}$ is given in (C.17) of the Supplement and where $\dot{\bfSigma}_{d} =\dot{r_d}\bfSigma (\dot{\gamma}_{d})$, for $d=0,1$ with
\begin{equation}\label{eq:asym_covariance_mle}
\bfSigma(\dot{\gamma}_{d})= 
\begin{pmatrix}
    1 & 0 & \dot{\gamma}_{d}
    \\
    0 &  (1 + \dot{\gamma}_{d})^2 & - (1 + \dot{\gamma}_{d})
    \\
    \dot{\gamma}_{d} & - (1 + \dot{\gamma}_{d}) & 1 + (1 + \dot{\gamma}_{d})^2
\end{pmatrix}.
\end{equation}
If the technical Condition~C.7 in the Supplement also holds for $d=0,1$, these estimators are the unique global maximizers of $\lik_{d,n}$ with probability tending to one.
\end{cor}
\begin{ex}[IPWTQP-based PWM estimator]\label{ex:pwm_ipw}
The IPWTQP-based version of the PWM estimator by \citet{hosking1987} of the GP parameters is defined as in \eqref{eq:pwm_gp_par}, 
but where in this case 
\begin{align*}
    &\widehat{P}_{d, n}^{(1)} := \int_0^{1}  \left(\widehat{\mathcal{Q}}_{d, n} \left(1 - t/t_n \right) -  \widehat{\mathcal{Q}}_{d, n} \left(1 - t_n^{-1} \right) \right)\diff t,
    \\&
    \widehat{P}_{d, n}^{(2)} := \int_0^{1} t \left( \widehat{\mathcal{Q}}_{d, n} \left(1 - t/t_n\right) -  \widehat{\mathcal{Q}}_{d, n} \left(1 -t_n^{-1} \right) \right)\diff t.
\end{align*}
\end{ex}
\begin{cor} \label{cor:IPWTQP_PWM}
Under the conditions in Theorem \ref{theo:conv_tail_quant_process} and provided that $\dot{\gamma}_d<1/2$, for $d=0,1$, the result in \eqref{eq:asym_normality} of Lemma~\ref{lem:asymp_EQTE} holds with
$\dot{\bfmu}_{d}=\dot\lambda_d\bfmu^{(\mathrm{PWM})}$, where $\bfmu^{(\mathrm{PWM})}$ is given in (C.18) of the Supplement and where $\dot{\bfSigma}_{d} = \dot{r}_d\bfSigma(\dot{\gamma}_{d})$ with
\begin{equation}\label{eq:asym_covariance_pwm}
\bfSigma (\dot{\gamma}_{d}) = 
 \begin{pmatrix}
 1 & 0  & \dot{\gamma}_{d}\\
           0 &  \frac{(1 - \dot{\gamma}_{d}) (2 - \dot{\gamma}_{d})^2 (2 \dot{\gamma}_{d}^2 - \dot{\gamma}_{d} + 1)}{(1 - 2 \dot{\gamma}_{d}) (3 - 2 \dot{\gamma}_{d})} & - \frac{(2 - \dot{\gamma}_{d}) (2 - 6 \dot{\gamma}_{d} + 7 \dot{\gamma}_{d}^2 - 2 \dot{\gamma}_{d}^3)}{(1 - 2 \dot{\gamma}_{d}) (3 - 2 \dot{\gamma}_{d})}\\
\dot{\gamma}_{d} & - \frac{(2 - \dot{\gamma}_{d}) (2 - 6 \dot{\gamma}_{d} + 7 \dot{\gamma}_{d}^2 - 2 \dot{\gamma}_{d}^3)}{(1 - 2 \dot{\gamma}_{d}) (3 - 2 \dot{\gamma}_{d})} & \frac{4 \dot{\gamma}_{d}^4 - 10 \dot{\gamma}_{d}^3 + 14 \dot{\gamma}_{d}^2 - 18 \dot{\gamma}_{d} + 7 }{(1 - 2 \dot{\gamma}_{d}) (3 - 2 \dot{\gamma}_{d})}
\end{pmatrix}.
\end{equation}
\end{cor}
\begin{ex}[IPWTQP-based MM estimator]\label{ex:mm_ipw}
The IPWTQP-based version of the moments estimator by \cite{dekkers1989} is defined as in \eqref{eq:mm_gp_par}, 
but where in this case
\begin{equation}\label{eq:ipw_moments}
\widehat{M}_{d, n}^{(j)} := \int_0^{1}  \left( \log \widehat{\mathcal{Q}}_{d, n} \left(1 - t/t_n\right) - \log \widehat{\mathcal{Q}}_{d, n} \left(1 - t_n^{-1} \right)\right)^j \diff t, \quad j = 1, 2.
\end{equation}
The main advantage of the MM procedure over the alternative estimators considered above is that its asymptotic theory does not require any restriction on the shape parameter $\gamma_d$. This additional flexibility, however, comes at a cost. Unlike the other estimators, the asymptotic behavior of the MM estimator cannot be derived directly from the general IPWTQP limit theory established in Theorem~\ref{theo:conv_tail_quant_process}. Instead, it requires a separate asymptotic analysis based on a log-transformed IPWTQP specifically tailored to the MM functional. For $0\leq t\leq1$, this process is defined as
\begin{equation*}
\widetilde{\mathcal{Y}}_{d, n}(t)
:=
 \sqrt{\ess} \left( \frac{\log \widehat{\mathcal{Q}}_{d, n} (1 - t /t_n) - \log \widehat{\mathcal{Q}}_{d, n} (1 - t_n^{-1})}{\dot{a}_{d} (t_n)/\dot{b}_{d}(t_n)} - \frac{t^{-\dot{g}_d} - 1}{\dot{g}_{d}^{-}} \right),
\end{equation*}
where $\dot{g}_d:=\min(\dot\gamma_d,0)$.
\end{ex}
\begin{theo} \label{theo:IPWTQP_MM}
Assume the conditions of Theorem~\ref{theo:conv_tail_quant_process}, and suppose that $\lim_{\tau\uparrow1}\dot Q_d(\tau)>0$. Assume that there is a rate function $\widetilde A_d$ with constant sign such that $\widetilde A_d(t)\to 0$ as $t\to\infty$, and for $x>0$,
\begin{equation}\label{eq:log_soc}
 \lim_{t\to\infty}\frac{\dot b_d(t)(\log\dot b_d(tx)-\log\dot b_d(t))/\dot a_d(t)-D_{\dot{g}_d}(x)}{\widetilde A_d(t)}
 =\sbf_{\dot{g}_d,\widetilde\rho_d}(x),\qquad \widetilde\rho_d<0,
\end{equation}
and $\sqrt{\ess}\widetilde A_d(t_n)\to\widetilde\lambda_d\in\Real$. Assume also
\begin{equation}\label{eq:mm_centering}
\lim_{n\to\infty}\sqrt{\ess}(\dot{a}_{d} (t_n)/\dot{b}_{d}(t_n) - \max(\dot\gamma_d,0))=
 \dot\eta_d\in\Real.
\end{equation}
Then, 
 for any $\varepsilon > 0$ and for $d = 0, 1$,
\begin{equation*}
 t^{\max \left(\dot{d}_d + 1 / 2,\ 0 \right) + \varepsilon} \left[\widetilde{\mathcal{Y}}_{d, n} (t) - (\mathscr{W}_{d,n} (1) - t^{-g_d - 1} \mathscr{W}_{d,n} (t)) - \widetilde{\lambda}_{d}  \sbf_{\dot{g}_d, \widetilde{\rho}_{d}} (1 / t) \right] = o_{\Prob} (1),
\end{equation*}
uniformly in $t \in (0, 1]$ as $n \rightarrow \infty$ where $\mathscr{W}_{d, n}$ is as in Theorem \ref{theo:conv_tail_quant_process}. Furthermore, 
    \begin{equation*}
        \sqrt{\ess}
        \begin{pmatrix}
            \dot{\bfA}_{0,n}^{-1} \left( \widehat{\bfxi}_{0, n} - \dot{\bfxi}_{0} \right)
            \\
            \dot{\bfA}_{1,n}^{-1} \left(\widehat{\bfxi}_{1, n} - \dot{\bfxi}_{1} \right)
        \end{pmatrix}
        \overset{d}{\rightarrow}
        \mathcal{N} \left(
            \begin{pmatrix}
                \dot{\bfmu}_{0}
                \\
                \dot{\bfmu}_{1}
            \end{pmatrix},
            \begin{pmatrix}
                 \dot{r}_{0} \dot{\bfSigma}_{0} & \bfzero
                \\
                \bfzero  &  \dot{r}_{1} \dot{\bfSigma}_{1}
            \end{pmatrix}
        \right)
    \end{equation*}
    where $\dot{\bfmu}_{d}$ is given in (C.20) of the Supplement
    and where $\dot{\bfSigma}_{d} = \bfSigma(\dot{\gamma}_{d})$ and where, if $\dot{\gamma}_{d} \geq 0$, we have
    \begin{equation}\label{eq:asym_covariance_mom}
    \bfSigma(\dot{\gamma}_{d}) = 
        \begin{pmatrix}
            1 & 0  & \dot{\gamma}_{d}
            \\
            0 &  \dot{\gamma}_{d}^2 + 1 & \dot{\gamma}_{d} - 1
            \\
        \dot{\gamma}_{d} & \dot{\gamma}_{d} - 1 & \dot{\gamma}_{d}^2 + 2
        \end{pmatrix}
    \end{equation} 
    while if $\dot{\gamma}_d<0$ we have
    \begin{equation}
     \bfSigma(\dot{\gamma}_{d}) = 
        \begin{pmatrix}
            1 & 0  & \dot{\gamma}_{d}
            \\
            0 &  \frac{(1 - \dot{\gamma}_{d})^2 (1 - 2 \dot{\gamma}_{d}) (6 \dot{\gamma}_{d}^2 - \dot{\gamma}_{d} + 1)}{(1 - 3 \dot{\gamma}_{d}) (1 - 4 \dot{\gamma}_{d})} & \frac{(1 - \dot{\gamma}_{d})^2 (-1 + 4 \dot{\gamma}_{d} - 12 \dot{\gamma}_{d}^2)}{(1 - 3 \dot{\gamma}_{d}) (1 - 4 \dot{\gamma}_{d})}
            \\
        \dot{\gamma}_{d} & \frac{(1 - \dot{\gamma}_{d})^2 (-1 + 4 \dot{\gamma}_{d} - 12 \dot{\gamma}_{d}^2)}{(1 - 3 \dot{\gamma}_{d}) (1 - 4 \dot{\gamma}_{d})}  & \frac{ -24 \dot{\gamma}_{d}^5 + 50 \dot{\gamma}_{d}^4 - 69 \dot{\gamma}_{d}^3 + 51 \dot{\gamma}_{d}^2 - 16 \dot{\gamma}_{d} + 2 }{(1 - 2 \dot{\gamma}_{d})(1 - 3 \dot{\gamma}_{d}) (1 - 4 \dot{\gamma}_{d})}
        \end{pmatrix}.
    \end{equation}
\end{theo}
A fixed shift of the observations ensures a positive upper endpoint without changing the quantile treatment effect. The logarithmic second-order condition~\eqref{eq:log_soc} and the centering condition~\eqref{eq:mm_centering} may impose additional restrictions on $k_n$. Under such restrictions, the admissible threshold sequence for MM can grow more slowly than that for ML or PWM. The additional centering term in \eqref{eq:mm_centering} is included in the asymptotic bias; it cannot in general be discarded.
\begin{ex}[IPWTQP-based Hill estimator]\label{ex:hill_ipw}
Note that the IPWTQP representation of the moment estimator in \eqref{eq:ipw_moments}, with $j=1$,  leads by multiplying  the integrand for $\indic(\widehat{\mathcal{Q}}_{d,n}(1-t/t_n)>\widehat{\mathcal{Q}}_{d,n}(1-t_n^{-1}))$ to the IPWTQP-based version of the Hill estimator \citep{hill1975,deuber2024} of $\dot{\gamma}_{d}>0$, for $d=0,1$, which is 
\begin{equation*}
\widehat{\gamma}_{d, n}=\frac{1}{\ess} \sum_{i = 1}^{n} \widehat{W}_{i,n}^{(d)} \left( \log Y_i - \log \widehat{\mathcal{Q}}_{d, n} (1 - t_n^{-1}) \right)\ind \left(Y_i > \widehat{\mathcal{Q}}_{d, n} (1 - t_n^{-1}) \right)
 \end{equation*} 
In this case we choose $\widehat{a}_{d,n}(t_n)=\widehat{b}_{d,n}(t_n)\widehat{\gamma}_{d,n}$, then the estimator in \eqref{eq:EQ_estimator} simplifies to  $\widehat{Q}_{d,n}(\tau_n)=\widehat{b}_{d,n}(t_n)x_n^{\widehat{\gamma}_{d,n}}$ \citep{weissman1978, deuber2024}.
\end{ex}
\begin{cor}\label{cor:ipwtqp_hill}
Assume the conditions of Theorem~\ref{theo:IPWTQP_MM} and $\dot\gamma_d>0$ for $d=0,1$. For the Hill estimator, with $\widehat\sigma_{d,n}=\widehat b_{d,n}(t_n)\widehat\gamma_{d,n}$, \eqref{eq:asym_normality} holds with
\begin{equation}\label{eq:asym_covariance_hill}
 \dot{\bfmu}_d=
 \begin{pmatrix}0\\ \dot\eta_d+\dot\gamma_d\widetilde\lambda_d/(1-\widetilde\rho_d)\\ \widetilde\lambda_d/(1-\widetilde\rho_d)\end{pmatrix},
 \qquad
 \dot{\bfSigma}_d=\dot r_d
 \begin{pmatrix}
 1&0&\dot\gamma_d\\
 0&\dot\gamma_d^2&\dot\gamma_d\\
 \dot\gamma_d&\dot\gamma_d&1+\dot\gamma_d^2
 \end{pmatrix}.
\end{equation}
This covariance matrix is positive semidefinite, and its shape-coordinate variance is strictly positive. Under the extrapolation conditions of Lemma~\ref{lem:asymp_EQTE}, its conclusion holds with $\dot\omega_d=\dot r_d\dot\gamma_d^2$ and $\dot\delta_d=\dot\eta_d+\dot\gamma_d\widetilde\lambda_d/(1-\widetilde\rho_d)$.
\end{cor}
\begin{rem}\label{rem:momB}
Writing $\widehat Q_{d,n}^{(\mathrm W)}(\tau_n)=\widehat b_{d,n}(t_n)x_n^{\widehat\gamma_{d,n}}$, the Hill-based interval used for the alternative procedure in the simulation study is
\begin{equation*}
 \widehat Q_{1,n}^{(\mathrm W)}(\tau_n)-\widehat Q_{0,n}^{(\mathrm W)}(\tau_n)
 \ \pm\ \frac{z_{1-\alpha/2}\log x_n}{\sqrt{\ess}}
 \left(\sum_{d=0}^1\widehat r_{d,n}
 (\widehat Q_{d,n}^{(\mathrm W)}(\tau_n)\widehat\gamma_{d,n})^2\right)^{1/2}.
\end{equation*}
Under Corollary~\ref{cor:ipwtqp_hill}, the extrapolation conditions of Lemma~\ref{lem:asymp_EQTE}, and $\dot\eta_d=\widetilde\lambda_d=0$ for both treatments, its limiting coverage is $1-\alpha$; see Remark~C.18 in the Supplement.
\end{rem}

The constant $\dot{r}_d$, for $d=0,1$, represents a variance-inflation factor for the asymptotic variances of the frequentist estimators of the EQTE.
Since $\ess=o(n)$, the constant $\dot{r}_d$ in \eqref{cond:Rexistence}  can be interpreted as the limit $\dot{r}_{d,n} \to \dot{r}_d$ as $n\to\infty$, where the finite-sample quantity $\dot{r}_{d,n}$ is defined as
\begin{equation*}
\dot{r}_{d,n}
=
\frac{n}{\ess}\Expect
\left(
\frac{\ind(D=d)}{\Prob^2(D=d\mid\bfX)}
\ind\left(
Y^{d}>\dot{F}_d^{\leftarrow}(1-t_n^{-1})
\right)
\right).
\end{equation*}
This suggests estimating $\dot{r}_d$ by replacing $\dot{r}_{d,n}$  with its empirical counterpart,
\begin{equation} \label{eq:def_Rhat}
\widehat{r}_{d, n} = 
 \frac{1}{\ess} \sum_{i = 1}^{n} \left(\widehat{W}_{i,n}^{(d)}\right)^2\ind \left( \sum_{j=1}^{n} \widehat{W}_{j,n}^{(d)} \ind (Y_j > Y_i) <  \ess\right).
\end{equation}
\begin{prop} \label{prop:cons_rhat}
 Under Condition \ref{cond:causalframework} and the assumptions of Theorem \ref{theo:conv_tail_quant_process}, it holds that $\widehat r_{d,n}=\dot r_d+o_\Prob(1)$, for $d = 0, 1$.
\end{prop}
%

%
%
%
\section{Bayesian inference for causal tail risk} \label{sec:bayes_asymp}
%
%
%
This section develops Bayesian inference for treatment effects in the tails of potential-outcome distributions. We study posterior inference for EQTE and comparison of the full posterior predictive tail distributions. These complementary perspectives quantify both differences at specified extreme quantiles and differences in the distribution of future extreme outcomes.
%
%
%
%
\subsection{Posterior inference for extremal quantile treatment effects}
%
%
Here we view the vector of GP parameters $\bfvartheta_d$ as random and endowed with prior distribution $\varPi$. Our objective is to construct a posterior distribution for the EQTE $\difQ_{Q}(\tau_n)$ in \eqref{eq:EQTE}. To this end, we first define a posterior distribution for $\bfvartheta$ and establish sufficient conditions on the prior $\varPi$ under which the resulting posterior satisfies desirable asymptotic properties.

For all measurable set $B \subset \Theta$, we define the pseudo-posterior distribution of $\bfvartheta$ by
\begin{equation} \label{eq:adjusted_post}
\varPi_{d,n}(B)
:=
\frac{
\int_B
\exp\left(
\widehat{r}_{d,n}^{-1}
\ess \lik_{d,n}(\bfvartheta)
\right)
\diff \varPi_d(\bfvartheta)
}{
\int_\Theta
\exp\left(
\widehat{r}_{d,n}^{-1}
\ess \lik_{d,n}(\bfvartheta)
\right)
\diff \varPi_d(\bfvartheta)
},
\end{equation}
for $d=0,1$, where $\lik_{d,n}$ denotes the loglikelihood in \eqref{eq:alt_expr_loglik}, $\widehat r_{d,n}$ is the estimator of the variance-inflation factor $\dot r_d$ defined in \eqref{eq:def_Rhat}, and its reciprocal calibrates the pseudo-loglikelihood. This correction is incorporated into the pseudo-posterior to appropriately calibrate its dispersion. In particular, in the absence of asymptotic bias, it ensures that credible intervals obtained from the induced posterior distribution of $\difQ_{Q}(\tau_n)$ attain asymptotically the nominal frequentist coverage level.

Here and throughout this section, write $\dot{\bfC}_{d,n}=\operatorname{diag}(1,\dot a_d(t_n))$ for the two-dimensional scale matrix; it is distinct from the augmented matrix $\dot{\bfA}_{d,n}$ in Section~\ref{sec:freq_asymp}.
\begin{cond} \label{cond:priors}
 For $d = 0, 1$, $\varPi_d$ admits a density $\pi_d$ such that:
\begin{inparaenum}
\item\label{cond:pisc} There are constants $D_1,D_2>0$ and $ \underline{n} \geq 1$, 
and a sequence $s= s_n>0 $, such that $s \to \infty$, $s =o(\sqrt{\ess})$, $  \log \ess=o(s^2)$ and: 
\begin{inparaenum}
\item[(a.1)]\label{piscbound}  
$\sup_{\bfvartheta\in\Theta: \|\bfvartheta-\dot{\bfC}_{d,n}^{-1}\dot{\bfvartheta}_d\|<s/\sqrt{\ess}} \left|
\frac{\pi_d(\gamma, \sigma \dot{a}_{d}(n/\ess))}{ \pi_d (\dot{\gamma}_{d},  \dot{a}_{d}(n/\ess))}-1
\right| \to 0
$ as $n \to \infty$;
\item[(a.2)]\label{posit} for all $n \geq \underline{n}$, $ D_1 \leq \pi_d (\dot{\gamma}_{d}, \dot{a}_{d}(n/\ess)) \dot{a}_{d} (n/\ess) \leq D_2$.
\end{inparaenum}
\item\label{cond:pish}  There are constants $C_1>0, C_2>0$ and a function $u: \Real \mapsto [0,\infty]$ integrable over $[-1, 0]$ such that $\sup_{\gamma>0}u(\gamma) <\infty$ and
$$
\pi_d(\gamma,\sigma\dot a_d(n/\ess))\dot a_d(n/\ess)\leq \max(C_1,C_2/\sigma)u(\gamma),\qquad (\gamma,\sigma)\in\Theta.
$$
\end{inparaenum}
Inequalities in (a.2)-(b) hold with probability tending to $1$, for fixed $D_1, D_2, C_1, C_2$ and function $u$, and convergence to $0$ in (a.1) holds in probability, if $\varPi_d$ is data-dependent.
\end{cond}

Note that these conditions encompass a broad range of prior distributions such as non-informative improper priors and informative data-dependent priors, see \cite{dombry2025}, as well as informative non-data dependent priors, provided that $\dot\rho_d<0$, see \cite{carl2025a}. 
\begin{lem}\label{theo:bayes_GP}
 Assume that conditions of Theorem~\ref{theo:conv_tail_quant_process}, the technical Condition~C.7 in the Supplement and Condition~\ref{cond:priors} hold, with $\dot\gamma_d>-1/2$ for $d=0,1$. 
 Then:
\begin{inparaenum}
\item{(Contraction rate)} \label{GP_posterior_contraction} There is a $M > 0$ such that for all positive sequences $\varepsilon_n \rightarrow 0$, satisfying $\sqrt{\ess} \varepsilon_n \rightarrow \infty$ as $n \rightarrow \infty$, 
\begin{equation*}
\varPi_{d, n} \left( \left\{ \bfvartheta  :  \Vert \dot{\bfC}_{d,n}^{-1} (\bfvartheta - \dot{\bfvartheta}_{d}) \Vert > \varepsilon_n \right\} \right) = O_{\Prob} \left( e^{-M \ess \varepsilon_n^2}\right) 
\end{equation*}
\item{(Bernstein-von Mises)} \label{GP_BVM} For all measurable sets $B \subset \mathbb R^2$, as $n \rightarrow \infty$,
\begin{equation*}
\underset{B \subset \mathbb R^2}{\sup} \left| 
\varPi_{d, n} \left( \left\{ \bfvartheta  : \sqrt{\ess} \dot{\bfC}_{d,n}^{-1} (\bfvartheta - \dot{\bfvartheta}_{d}) \in B \right\} \right) - 
\mathcal{N} \left( B; \bfZ_{d, n}, \dot{r}_{d} \dot{\bfI}_{d}^{-1} \right)
\right| = o_{\Prob} (1),
\end{equation*}
where $\bfZ_{d,n}$ is a random vector satisfying $\bfZ_{d,n}\overset{d}{\rightarrow}\mathcal N(\dot\lambda_d\dot{\bfmu}^{(\mathrm B)}_d,\dot r_d\dot{\bfSigma}^{(\mathrm B)}_d)$, with $\dot{\bfmu}^{(\mathrm B)}_d$ defined in (D.4) of the Supplement, and
\begin{equation}\label{eq:gp_information}
\dot{\bfI}_{d}^{-1} =
 \begin{pmatrix}
 (1 + \dot{\gamma}_{d})^2 & -(1 +  \dot{\gamma}_{d})\\
  -(1 +  \dot{\gamma}_{d}) & 2 (1 +  \dot{\gamma}_{d})
\end{pmatrix}, \;
\dot{\bfSigma}^{(\mathrm B)}_{d} =
\begin{pmatrix}
(1 + \dot{\gamma}_{d})^2 & -(1 +  \dot{\gamma}_{d})\\
-(1 +  \dot{\gamma}_{d}) & 1 +  (1 +  \dot{\gamma}_{d})^2
\end{pmatrix}.
\end{equation}
    \end{inparaenum}
\end{lem}
%

Lemma~\ref{theo:bayes_GP}\ref{GP_posterior_contraction} gives Gaussian exponential contraction around the true rescaled parameter. Part~\ref{GP_BVM} gives total-variation convergence to a Gaussian law with random mean $\bfZ_{d,n}$ and covariance $\dot r_d\dot{\bfI}_d^{-1}$. Multiplication of the pseudo-loglikelihood by $\widehat r_{d,n}^{-1}$ calibrates the posterior variance of the shape parameter to its sampling variance. Thus, when $\dot\lambda_d=0$, marginal credible intervals for $\dot\gamma_d$ have asymptotically nominal frequentist coverage. The covariance of the random center is $\dot r_d\dot{\bfSigma}_d^{(\mathrm B)}$, which differs from the posterior covariance in the scale coordinate.

Conditionally on the data, let $\widetilde{\bfvartheta}_0$ and $\widetilde{\bfvartheta}_1$ be independent with distributions $\varPi_{0,n}$ and $\varPi_{1,n}$. For a given $\tau_n$, define the map $\mathcal T_{d,n}:\Theta\to\Real$ by
\[
\mathcal T_{d,n}(\gamma,\sigma)
=\widehat b_{d,n}(t_n)+\sigma D_\gamma(x_n).
\]
where $h_0(x)=\log x$.
The induced extreme-quantile posterior is $\varPhi_{d,n}=\varPi_{d,n}\circ\mathcal T_{d,n}^{-1}$. Define the treatment contrast by
$\mathscr T_n(\bfvartheta_0,\bfvartheta_1)
=\mathcal T_{1,n}(\bfvartheta_1)-\mathcal T_{0,n}(\bfvartheta_0)$.
The EQTE posterior is $\varPsi_n=(\varPi_{0,n}\otimes\varPi_{1,n})\circ\mathscr T_n^{-1}$, consistently with \eqref{eq:EQTE}.
For endpoint inference ($\tau_n=1$), assume that both shape priors are supported on $(-1/2,0)$ and use $D_\gamma(\infty)=-1/\gamma$ for $\gamma<0$. This  makes the endpoint difference well defined for every posterior draw.
\begin{cor} \label{cor:bayes_EQTE}
Under the conditions of Lemma~\ref{theo:bayes_GP}, with $\dot\rho_d<0$ for $d=0,1$, $\log(x_n)=o(\sqrt{\ess})$ when $\max_d\dot\gamma_d\geq0$, and the negative-shape prior restriction stated above when $\tau_n=1$, the following hold:
\begin{inparaenum}
\item{(Contraction rate)} \label{EQTE_posterior_contraction} There is an $M>0$ such that, for every positive sequence $\varepsilon_n\to0$ satisfying $\sqrt{\ess}\varepsilon_n\to\infty$ and, when $\max_d\dot\gamma_d\geq0$, $\varepsilon_n\log(x_n)\to0$, 
\begin{equation*}
\varPsi_{n}\left( \left\{ \widetilde{\difQ_{Q}}(\tau_n)  :  \left| \frac{\widetilde{\difQ_{Q}}(\tau_n) - \difQ_Q(\tau_n)}{\dot{w}_n} \right|  > \varepsilon_n \right\} \right) = O_{\Prob} \left( e^{-M \ess \varepsilon_n^2}\right) 
\end{equation*}
where $\dot{w}_{d, n}$ and $\dot{w}_n$ as defined in Lemma \ref{lem:asymp_EQTE}.
\item{(Bernstein-von Mises)} \label{EQTE_BVM} For all measurable sets $B \subset \Real$, as $n \rightarrow \infty$,
\begin{equation*}
\underset{B \subset \Real}{\sup} \left| 
\varPsi_{n}\left( \left\{ \widetilde{\difQ_{Q}}(\tau_n)  :  \frac{\sqrt{\ess} (\widetilde{\difQ_{Q}}(\tau_n)  - \difQ_Q(\tau_n))}{\dot{w}_{n}} \in B \right\} \right)- 
\mathcal{N} \left( B; Z_{n}, \dot{\phi}\right)
\right| = o_{\Prob} (1),
\end{equation*}
where $Z_n\overset{d}{\rightarrow}\mathcal N(\dot\nu,\dot\phi)$,
$\dot\nu=\dot\lambda_1\min(1,\dot c)\dot\nu_1-\dot\lambda_0\min(1,\dot c^{-1})\dot\nu_0$, 
$\dot\phi=\min(1,\dot c^2)\dot\phi_1+\min(1,\dot c^{-2})\dot\phi_0$, 
with $\dot c$ as in Lemma~\ref{lem:asymp_EQTE}, $\bfu_\gamma=(1,-\min(\gamma,0))^\top$ and 
%
\begin{equation}\label{eq:bayes_EQ_constants}
\begin{split}
\dot\nu_d&=\bfu_{\dot\gamma_d}^{\top}\dot{\bfmu}_d^{(\mathrm B)}-\frac{\min(\dot\gamma_d,0)}{\min(\dot\gamma_d,0)+\dot\rho_d},\\
\dot\phi_d&=\dot r_d\bfu_{\dot\gamma_d}^{\top}\dot{\bfI}_d^{-1}\bfu_{\dot\gamma_d}
=\dot r_d(1+\dot\gamma_d)^2(1+2\dot\gamma_d\ind(\dot\gamma_d<0)).
\end{split}
\end{equation}
\item{(Coverage probability)} \label{EQTE_cov} If $\dot\lambda_d=0$, for $d = 0, 1$ such that $\dot{\gamma}_{d} = \max(\dot{\gamma}_{0}, \dot{\gamma}_{1})$, then, for any $0 < \alpha < 1$, we have 
\begin{equation*}
\lim_{n \rightarrow \infty} \Prob 
\left(
\difQ_Q(\tau_n)\in [\varPsi_n^{\leftarrow}(\alpha/2),\, \varPsi_n^{\leftarrow}(1-\alpha/2)]
\right)=1-\alpha.
\end{equation*}
where $\varPsi_n^{\leftarrow}(p)$ is the $p$-quantile of $\varPsi_n$.
\end{inparaenum}
\end{cor}
%
%

%
%
%
\subsection{Comparing posterior predictive tail distributions}\label{sec:predictive_tail}
%
%
%
When the inferential target is a quantile associated with an extreme level beyond the range directly supported by the observed sample, namely $\tau_n>1-1/n$, the problem is intrinsically predictive in nature: inference concerns a future outcome that is more extreme than those observed so far. In such settings, it is therefore natural to complement quantile extrapolation with a genuinely predictive approach, along the lines of \citet{padoan2025statistical}.

Let $\bfY_n=(Y_1,\dots,Y_n)$ be a sample and consider an out-of-sample random variable $Y_{n+1}$, independent of $\bfY_n$, associated to the potential outcome $Y^{(d)}$ under treatment $d$, and distributed according to the potential outcome distribution $\dot F_d$, for $d=0,1$. We define the corresponding tail-predictive potential outcome distribution as
\[
\dot H_d^{\star}(\cdot)
:=
\Prob\!\left(
Y^{(d)}\leq \cdot
\,\middle|\,
Y^{(d)}>\dot b_d(t_n),\,\bfY_n
\right),
\qquad d=0,1.
\]
Posterior inference for the EQTE $\difQ_Q(\tau_n)$ is based on a high quantile level satisfying $\tau_n>1-t_n^{-1}$. Under this parametrization, inference on $\difQ_Q(\tau_n)$ can equivalently be expressed as inference on the difference between the $\tau_n^\star$-quantiles of the two tail predictive potential-outcome distributions, namely $\dot Q_1^\star(\tau_n^\star)-\dot Q_0^\star(\tau_n^\star)$, 
where $\tau_n^\star= 1-x_n^{-1}$. This representation recasts the comparison of extremal quantiles as a comparison between the predictive distributions of future extreme outcomes under the two treatments.

A natural question arises whether one should base the conclusions about treatment effects on a single $\tau_n$ or on multiple values. The goal of this section is to provide a procedure for evaluating the extreme treatment effects without depending on a particular $\tau_n$. According to the Bayesian literature, a standard approach to estimate the distribution $\dot H_d^{\star}$ is by using the posterior predictive distribution
\[
\widehat{H}_{d,n}^\star(y) = \int_\Theta H_{\bfvartheta} (y- \widehat b_{d,n}(t_n)) \diff \varPi_{d,n}(\bfvartheta), \quad d=0,1.
\]
For $\nu\geq1$, the $\nu$-Wasserstein distance is $\mathcal W_\nu(G_1,G_2)=\{\int_0^1|G_1^{\leftarrow}(\tau)-G_2^{\leftarrow}(\tau)|^\nu\diff\tau\}^{1/\nu}$, where $G^{\leftarrow}(\tau)=\inf\{y:G(y)\geq\tau\}$.
Proposition~D.7 in the Supplement establishes the contraction rate of $\widehat{H}^{\star}_{d,n}$ in Wasserstein distance, impliing that it consistently approximates the true tails. We defer its statement and proof there to save space.

Now, we focus on the following system of hypothesis
\[
\begin{cases}
\mathcal{H}_0: \, \lim_{x \to \dot{x}^\star}  \dot{\overline{F}}_{1}(x)/\dot{\overline{F}}_{0}(x)=1,\\
\mathcal{H}_1: \, \lim_{x \to \dot{x}^\star}  \dot{\overline{F}}_{1}(x)/\dot{\overline{F}}_{0}(x)\neq 1,
\end{cases}
\]
where $\dot{x}^\star$ is the smallest between the endpoints of $\dot{x}^\star_0$ and $\dot{x}^\star_1$ of $\dot{F}_0$ and $\dot{F}_1$. In particular, under $\mathcal{H}_0$ this means that $\dot{x}^\star\equiv \lim_{t \to \infty}\dot{Q}_{0}(1-1/t)=\lim_{t \to \infty}\dot{Q}_{1}(1-1/t)$.
Under $\mathcal H_0$, the two distributions are tail-equivalent: their survival-function ratio tends to one at the common upper endpoint.
Consider the metric $\mathcal{T}_{n,\nu}:=\mathcal{W}_{\nu}(\dot{H}_{0}^\star,\dot{H}_{1}^\star)$, which can be viewed as the $L_\nu$ distance between  the quantile functions of the tail-predictive potential outcome distributions.
We define the test statistic 
$$
\widehat{\mathcal{T}}_{n,\nu}:=\mathcal{W}_{\nu}(\widehat{H}_{0,n}^\star, \widehat{H}_{1,n}^\star) = \left\lbrace \int_0^1 |\widehat{Q}_{0,n}^\star(\tau)- \widehat{Q}_{1,n}^\star(\tau)|^\nu \diff \tau  \right\rbrace^{1/\nu},
$$
which can be used for testing equivalence between the tails of the tail predictive potential outcome distributions. 
\begin{theo}\label{theo:teststat}
Assume Condition~\ref{cond:soc}, $\dot\rho_d<0$ for $d=0,1$, and the null hypothesis. If $\dot{\gamma}\equiv \dot{\gamma}_{1}=\dot{\gamma}_{0}< 1/\nu$, with $\nu \geq 1$: 
\begin{inparaenum}
\item letting $\dot{c} \equiv  \lim_{t \to \infty} t^{-\dot{\gamma}}\dot{a}_{0}(t)=\lim_{t \to \infty} t^{-\dot{\gamma}}\dot{a}_{1}(t)>0$, as $n \to \infty$
\[
\frac{\mathcal{T}_{n, \nu}}{\dot{c}(t_n)^{\dot{\gamma}}}= O(1/\sqrt{k_n}) + O\left( \frac{\mathscr{D}_{Q}(1-t_n^{-1})}{\dot{c}(t_n)^{\dot{\gamma}}}\right).
\]
\item  If  the remaining conditions of Proposition~D.7 in the Supplement are also satisfied and $\dot{\lambda}_{1}=\dot{\lambda}_{0}=0$, $\mathscr{D}_{Q}(1-t_n^{-1})=o(n^{\dot{\gamma}}k_n^{-1/2-\dot{\gamma}})$ as $n \to \infty$,  under a Skorohod's construction 
\begin{align}
\frac{\sqrt{k_n}\widehat{\mathcal{T}}_{n,\nu}}{\dot{c}(t_n)^{\dot{\gamma}}}  
\label{eq:weakconvtest}
= \left\lbrace
\int_0^1 \left| 
(\boldsymbol{\xi}_0-\boldsymbol{\xi}_1)^\top
\boldsymbol{w}_{\dot{\gamma}}(u) \right|^\nu du
\right\rbrace^{1/\nu} +o_{\mathbb{P}}(1)
\end{align}
where $\boldsymbol w_{\dot\gamma}(u)=(1,q_{\dot\gamma}(1/u),D_{\dot\gamma}(1/u))^\top$, with continuous extension $\boldsymbol w_0(u)=(1,(\log u)^2/2,-\log u)^\top$, and with $\boldsymbol{\Sigma} \equiv \boldsymbol{\Sigma}(\dot\gamma) $ as in \eqref{eq:asym_covariance_mle}, $(\boldsymbol{\xi}_0,\boldsymbol{\xi}_1 )\equiv (\boldsymbol{\xi}_{0,n},\boldsymbol{\xi}_{1,n} )$ is a sequence of random vectors 
$$
\left(\begin{matrix}\boldsymbol{\xi}_0 \\ \boldsymbol{\xi}_1 \end{matrix}\right) \sim \mathcal{N}\left(
\left( \begin{matrix}
\boldsymbol{0}\\
\boldsymbol{0}
\end{matrix} \right),
\left(
\begin{matrix}
	\dot{r}_0 \boldsymbol{\Sigma} & \boldsymbol{0}\\
	\boldsymbol{0} & \dot{r}_1 \boldsymbol{\Sigma}
\end{matrix}
\right)
\right).
$$
\end{inparaenum}
\end{theo}
The results of Theorem \ref{theo:teststat} require a first order agreement between the tails $\overline{F}_d$, $d=0,1$, without requiring instead that the second order conditions hold with same rate functions and second-order parameters.
An example of models satisfying the assumption of  Theorem \ref{theo:teststat} is simply obtained by members of the Hall-Welsh class \citep{hall1985}, whose quantile function satisfies $Q(1-1/t)= \kappa t^{\gamma}(1 + \frac{\gamma \beta t^{\rho}}{\rho}+o(t^{\rho}))$ as $t \to \infty$, with $\gamma>0$, $\rho<0$, $\kappa>0$ and $\beta\ne0$; it is suffices that $\dot{F}_{d}$, $d=0,1$ are Hall-Welsh with common $\dot{\kappa}$ and $\dot{\gamma}$ but different $\dot{\beta}_{d}$ and $\dot{\rho}_{d}$, provided that $\sqrt{k_n}(t_n)^{\max(\dot{\rho}_{0},\dot{\rho}_{1})}=o(1)$.
%

$\mathcal{H}_0$ can be rejected whenever  
$
\sqrt{k_n}\widehat{\mathcal{T}}_{n,\nu} > \widehat{q}_{n,1-\alpha} \widehat\sigma_n,
$
where $\widehat\sigma_n=(\widehat\sigma_{0,n}+\widehat\sigma_{1,n})/2$ and $\widehat{q}_{n,1-\alpha}$ is any consistent estimator of the ($1-\alpha$)-quantile of the random variable on the right-hand side of \eqref{eq:weakconvtest}, and the scale estimators satisfy $\widehat{\sigma}_{d,n}=\dot{a}_{d,0}(t_n) (1+o_{\mathbb{P}}(1))$, $d=0,1$.  
For example, if $\nu=2$, the right-hand side of \eqref{eq:weakconvtest} follows the distribution of 
$\left(\zeta_1 Z_1^2+\zeta_2 Z_2^2+\zeta_3 Z_3^2\right)^{1/2}$, where for $i=1,2,3$, $Z_i\stackrel{\mathrm{iid}}{\sim}\mathcal N(0,1)$, and $\zeta_i$ are the eigenvalues of
$\bfM=(\dot r_0+\dot r_1)\bfSigma^{1/2}\bfW(\dot\gamma)\bfSigma^{1/2}$, with 
$\bfW(\dot\gamma)=\int_0^1\boldsymbol w_{\dot\gamma}(u)\boldsymbol w_{\dot\gamma}(u)^\top\diff u$.
 Substituting consistent estimators of $\dot\gamma,\dot r_0,\dot r_1$ on the above quantities and solving $\Prob(\sum_{j=1}^3\widehat\zeta_{n,j}Z_j^2\leq x^2)=1-\alpha$, for $x\geq0$, we obtain a consistent critical value.
Since $\mathcal T_{n,\nu_1}\leq\mathcal T_{n,\nu_2}$ for $1\leq\nu_1\leq\nu_2$, larger values of $\nu$ put more weight on far tail discrepancies. 
The choice of $\nu$ must satisfy the moment and prior-support conditions above. Section~D.7 of the Supplement describes the computation of posterior predictive distributions and their Wasserstein distance.
Under all the assumptions of Theorem~\ref{theo:teststat}(b), the type I error probability converges to $\alpha\in(0,1)$. Tail equivalence alone is not sufficient for this calibration; the theorem also requires negligible second-order bias and the stated rate for the intermediate-quantile difference.

%
%
%
%
Matching tail shape and scale alone does not characterize tail equivalence when the shape is nonpositive as location, including a finite endpoint, also matters (see Lamma D.13 in the Supplement). For positive shape, fixed location shifts do not affect tail equivalence, yet equivalent  tails need not satisfy  the  rate condition on $\mathscr{D}_Q(1-t_n^{-1})$  in Theorem~\ref{theo:teststat}(b) for some practically useful effective sample size sequence $(\ess)$. Therefore, we propose a pooled test statistic 
$\overline{\mathcal T}_{n,\nu}$ for testing tail-equivalence that does not require such a rate and is sensitive to location shifts under light- and short-tailed models, while much less sensitive with the heavy-tailed models.

In particular, define $\widetilde{\mathcal T}_{n,\nu}
=\mathcal W_\nu(\widehat H_{0,n}^{\star},\widehat H_{1,n}^{\star})$, where $\widetilde H_{d,n}^{\star}(y)=\widehat H_{d,n}^{\star}(y+\widehat b_{d,n}(t_n))$ is a posterior predictive distribution for threshold excesses. 
Define $\overline{\mathcal T}_{n,\nu}=(1-S_n)\widetilde{\mathcal T}_{n,\nu}+S_n\widehat{\mathcal T}_{n,\nu}$, where $S_n=\prod_{d=0,1}\varPi_{d,n}((\gamma,\sigma):\gamma\leq\epsilon_n)$ and $\epsilon_n>0$ is a deterministic sequence, satisfying $\epsilon_n\to0$ and $\log \ess=o(k_n\epsilon_n^2)$.
The posterior weight retains location information when both tails have nonpositive shape and removes the thresholds when at least one shape is positive. A possible choice to satisfy $\log \ess =o(k_n\epsilon_n^2)$ is $\epsilon_n=\ess^{-2/5}$.

\begin{theo}\label{theo:combined_tail_test}
Assume the conditions of Proposition~D.7 in the Supplement, with $\dot\rho_d<0$ for $d=0,1$, and $\log \ess=o(k_n\epsilon_n^2)$. Then
\begin{inparaenum}
\item\label{res:combined_null} Under $\mathcal H_0$ and $\dot\lambda_0=\dot\lambda_1=0$, let $\dot\gamma$ and $\dot c$ be the common shape and scale in Theorem~\ref{theo:teststat} and $(\bfxi_{0,n},\bfxi_{1,n})$ the  vectors  in the Skorohod's construction therein,
\begin{equation}\label{eq:combined_tail_limit}
\frac{\sqrt{k_n}\,\overline{\mathcal T}_{n,\nu}}{\dot c\,t_n^{\dot\gamma}}=\left(\int_0^1
\left|(\boldsymbol\xi_0-\boldsymbol\xi_1)^\top
\overline{\boldsymbol w}_{\dot\gamma}(u)\right|^\nu\diff u\right)^{1/\nu} + o_{\Prob}(1),
\end{equation}
where $\overline{\boldsymbol w}_\gamma(u)=\bfw_\gamma(u)-(1,0,0)^\top$, if $\gamma>0$ and   $\overline{\boldsymbol w}_\gamma(u)=\bfw_\gamma(u)$, if $\gamma\leq0$; 
with $\overline{\boldsymbol w}_0(u)=(1,(\log u)^2/2,-\log u)^\top$. No separate rate on $\dot b_1(t_n)-\dot b_0(t_n)$ is needed.
\item\label{res:combined_consistency} For pair of distributions satisfying the stated assumptions but not tail-equivalent,
\[
\frac{\sqrt{k_n}\,\overline{\mathcal T}_{n,\nu}}
{\widehat\sigma_n}
\ \overset{\Prob}{\to}\ \infty,
\]
where $\widehat\sigma_{d,n}$ are the consistent local ML scale estimators of Corollary~\ref{cor:IPWTQP_MLE}.
\end{inparaenum}
\end{theo}

Let $\widehat\gamma_n$ be a consistent pooled shape estimator under the null, constrained to $(-1/2,1/\nu)$, and use the consistent variance-inflation estimators $\widehat r_{d,n}$ in \eqref{eq:def_Rhat}. Simulate from $\bfZ_n\sim\mathcal N(0,(\widehat r_{0,n}+\widehat r_{1,n})\boldsymbol\Sigma(\widehat\gamma_n))$ conditionally on the data. 
Use the ($1-\alpha$)-quantile $\widehat q^{\,\mathrm{comb}}_{n,1-\alpha}$ of
$(1-S_n)\|\bfZ_n^\top\overline{\boldsymbol w}_{\widehat\gamma_n}\|_{L_\nu(0,1)}
+S_n\|\bfZ_n^\top\boldsymbol w_{\widehat\gamma_n}\|_{L_\nu(0,1)}$, 
where $\widetilde{\boldsymbol w}_\gamma=\boldsymbol w_\gamma-(1,0,0)^\top$. 
Rejecting $\mathcal H_0$ when $\sqrt{k_n}\,\overline{\mathcal T}_{n,\nu}
>\widehat q^{\,\mathrm{comb}}_{n,1-\alpha}
\widehat\sigma_n$, implies a rejection rate that asymptotically reaches $\alpha$ under the setup of part~\ref{res:combined_null}, which under $\mathcal H_1$ tends asymptotically to one under the set up of part~\ref{res:combined_consistency}, whenever the critical values remain bounded in probability. Using $S_n$ in the critical value also gives the correct calibration at $\dot\gamma=0$; selecting the kernel by the sign of $\widehat\gamma_n$ alone need not do so. These assertions are pointwise in the fixed tail parameters. The proof and computation details are in Sections~D.6 and~D.7 of the Supplement.

\section{Simulation study} \label{sec:sim_study}
%
%
%
\subsection{Data generating mechanism} \label{sec:sim_dgm}

Following \cite{zhang2018} and \cite{deuber2024}, we consider a univariate covariate $\bfX \equiv X \sim \text{Unif}(0, 1)$ and the propensity score function $\Prob (D = 1 \vert X = x) = 1/2 x^2 + 1/4$. This reflects a scenario where the probability of receiving the treatment increases with the covariate but is still bounded between $1/4$ and $3/4$, with a marginal treatment assignment probability of $5 / 12$. 
For the potential outcome distributions, we consider a combination of heavy-, light-, and short-tailed distributions in the list of models (a)-(f) in Section  E.1 of the Supplement. 
    
Model (a) falls within Example \ref{ex:prop_tail} representing a scenario where the population of interest consists of two subpopulations, a heavy-tailed and a light-tailed. 
 The relative proportions of the two subpopulations depend here on the covariate, while the effect of the treatment  decreases the weight of the tail of the heavy-tailed subpopulation. 
    In this case we have $\difQ_Q(\tau_n)/\dot Q_0(\tau_n)\to-1$ as, $n\to\infty$, and asymptotically the uncertainty in estimating $\dot Q_1(\tau_n)$ becomes negligible compared to that of $\dot Q_0(\tau_n)$.
 Model (b) is another model with heavy-tailed potential outcome distributions and is a special case of both the heavy-tailed heteroscedastic regression models in Example \ref{ex:het_regr} and the proportional tails models in Example \ref{ex:prop_tail}. 
    The effect of the treatment changes in the error distribution. 
    However, unlike in model (a), the potential outcome distributions are tail equivalent, i.e. $(1-\dot F_1(y))/(1-\dot F_0(y))-1\to0$ as $y\to\infty$. For the stated second-order rates and intermediate sequence, the remaining quantile difference is negligible at the inferential scale; tail equivalence alone does not imply this rate.
    Models (c) and (d) are examples of light-tailed homoscedastic regression models and both fall within the class of proportional tail models in Example \ref{ex:prop_tail}.
    In model (c), the treatment divides the error scale by $2$, and hence divides its variance by $4$, while in model (d) it instead changes the error distribution.
 In both of these models, uncertainty in estimating $\dot Q_0(\tau_n)$ and $\dot Q_1(\tau_n)$ contributes to uncertainty in estimating $\difQ_Q(\tau_n)$.
    However, the potential outcome distributions in the latter model are tail equivalent while this is not the case in the former.
    Finally, models (e) and (f) represent scenarios where the potential outcomes are both short-tailed with the same upper endpoint. 
    In the former model, the covariate and treatment affect the rate at which the endpoint is approached; this model also belongs to the class of proportional tails models.
    In the latter model, the relation between the covariate and the potential outcomes is instead described by the survival Clayton copula. 
    For this copula, large values of $Y^{(d)}$ and $X$ cluster together, and it is thus a special case of Example \ref{ex:tail_conc} for which asymptotically only observations in a shrinking neighbourhood around the upper endpoint of $X$ are relevant for the inference on tail quantiles. 
    Moreover, for the particular choice of the marginal distribution, this model is tail equivalent. 
    All models satisfy Condition~\ref{cond:causalframework}, the second-order requirement in Condition~\ref{cond:soc}\ref{en_sec_order_1} and the inflation-factor limit~\eqref{cond:Rexistence}. 
Table~\ref{table:sim_details} displays the extreme value indices $\dot\gamma_0$ and $\dot\gamma_1$, the second-order rate parameters $\dot\rho_0$ and $\dot\rho_1$, and the inflation factors $\dot r_0$ and $\dot r_1$. 
    See Section E of the Supplement for more details.

\begin{table}[t!]
    \centering
    \caption{Details on the simulation models}
    \begin{tabular}{c|cccccc}
        \hline
        & Model (a) & Model (b) & Model (c) & Model (d) & Model (e) & Model (f) \\
        \hline
        $\dot\gamma_0$ & 1/2 & 1/3 & 0 & 0 & -1/3 & -1/3 \\
        $\dot\gamma_1$ & 1/3 & 1/3 & 0 & 0 & -1/4 & -1/3 \\
        \hline
        $\dot\rho_0$ & -1 & -1 & -1 & $-\infty$ & -1 & -1  \\
        $\dot\rho_1$ & -1 & -2/3 & -1 & $-1$ & -1  & -2/3\\
        \hline
        $\dot r_0$ & 2.03 & 2.20 & 2.22 & 2.54 & 2.26 & 4 \\
        $\dot r_1$ & 2.45 & 2.24 & 1.90& 1.90 & 2.06 & $4/3$  \\
        \hline
    \end{tabular}

    \vspace{0.5em}
    \begin{minipage}{\linewidth}
    \footnotesize
        The values of $\dot r_d$ are obtained by numerical integration of the formulas in Examples~\ref{ex:het_regr}--\ref{ex:tail_conc}. The notation $\dot\rho_0=-\infty$ in Model~(d) denotes an exactly exponential upper tail, with zero approximation bias; no formula involving a finite second-order parameter is evaluated at $-\infty$.
    \end{minipage}
    \label{table:sim_details}
\end{table}

%
%
\subsection{Results for extreme quantile treatment inference} \label{sec:sim_EQTE}
%
%
%
For each model, we simulate $N = 5000$ data sets of size $n = 1000, 2000, 5000$ and conduct inference on the extreme quantile treatment effect for the quantile levels $1 - \tau_n = 5 / n, 1 / n, 5 / (n \log n)$. For models (b)-(f) we set $k_n = \lfloor n^{0.5} \rfloor$ and $k_n = \lfloor n^{0.6} \rfloor$ for all the other models, satisfying Condition \ref{cond:soc}\ref{en_sec_order_bias}, with $\dot\lambda_d=0$.
Following \cite{deuber2024}, we use the logistic power series estimator for the propensity score, introduced in Example \ref{ex:sieve_estimation} with $h_n = 1 + \lfloor 2 n^{1/11} \rfloor$. 
 Assumption~\eqref{eq:cons_propensity_scores} is satisfied for all considered models for such a choice of $h_n$. 
We compare the finite-sample performance of the estimators (\emph{ML}, \emph{PWM}, \emph{MM}) in Section~\ref{sec:freq_asymp}, the Bayesian approach (\emph{Bayes}) in Section~\ref{sec:bayes_asymp}, and the non-extrapolating method of \cite{zhang2018} (\emph{Zhang}).
For the heavy-tailed models (a) and (b), we additionally compare the method of \cite{deuber2024} (\emph{Deuber}) and our variant thereof (\emph{Hill}); see Remark~\ref{rem:momB}.
We assess point estimation accuracy and the coverage of $95$\% confidence and credible intervals, using the posterior median as the Bayesian point estimate.
 Implementation details of the competing methods are given in Section~E.2 of the Supplement.
For all simulation settings, we use the same maximum data information prior $\pi_{0} (\bfvartheta) \equiv \pi_{1} (\bfvartheta) \propto \exp(-(1 + \vartheta_1)) / \vartheta_2$, illustrated in \cite{dombry2025} for the Bayesian approach. 
This prior satisfies Condition \ref{cond:priors}. 
For all the considered models, the technical Condition ~C.7 in the Supplement is satisfied, guaranteeing global uniqueness and consistency of the ML, as well posterior contraction; see Remark E.1 in the Supplement.

Figure~E.2 in the Supplement shows the median absolute error of the frequentist estimates and the posterior median of $\difQ_Q(\tau_n)$. No method dominates across all models and sample-size configurations.
In the heavy-tailed models (a) and (b), the \emph{PWM}, \emph{MM}, \emph{Hill}, and \emph{Deuber} methods generally achieve lower median absolute error than the likelihood-based methods \emph{ML} and \emph{Bayes}.
    This agrees with the smaller asymptotic variances of \emph{MM}, \emph{Hill}, and \emph{Deuber} in heavy-tailed settings.
    The non-extrapolating estimator \emph{Zhang} exibhits generally larger median absolute errors at $\tau_n=1-5/n$, and its relative performance at the more extreme levels is model-dependent.
    Its  small errors with the tail-equivalent models may be due to cancellation between the two marginal quantiles. A similar explanation may apply to Model~(e), where the two distributions share the same upper endpoint.

Figure~E.3 in the Supplement reports empirical coverage of the $95$\% confidence and credible intervals for $\difQ_Q(\tau_n)$. Bayesian coverage is comparatively stable across configurations and generally close to $95$\%, although some undercoverage remains and overcoverage is visible in Model~(f), at small sample sizes.
Coverage of the frequentist methods is more model-dependent and often underperform the Bayesian one. See Section E.5.1 for a detailed explanation for each individual model.

 The EVT-based frequentist intervals generally have smaller mean lengths than the Bayesian intervals, especially in the heavy-tailed models; see Figure~E.4 in the Supplement. Additional results on rejection of a zero EQTE are reported in
Figure~E.5 in the Supplement and should be interpreted alongside coverage of the true effect.

%
%
\subsection{Results for testing tail equivalence} \label{sec:sim_tail_equiv}
\begin{figure}[t!]
	\centering
	\includegraphics[width=.8\textwidth]{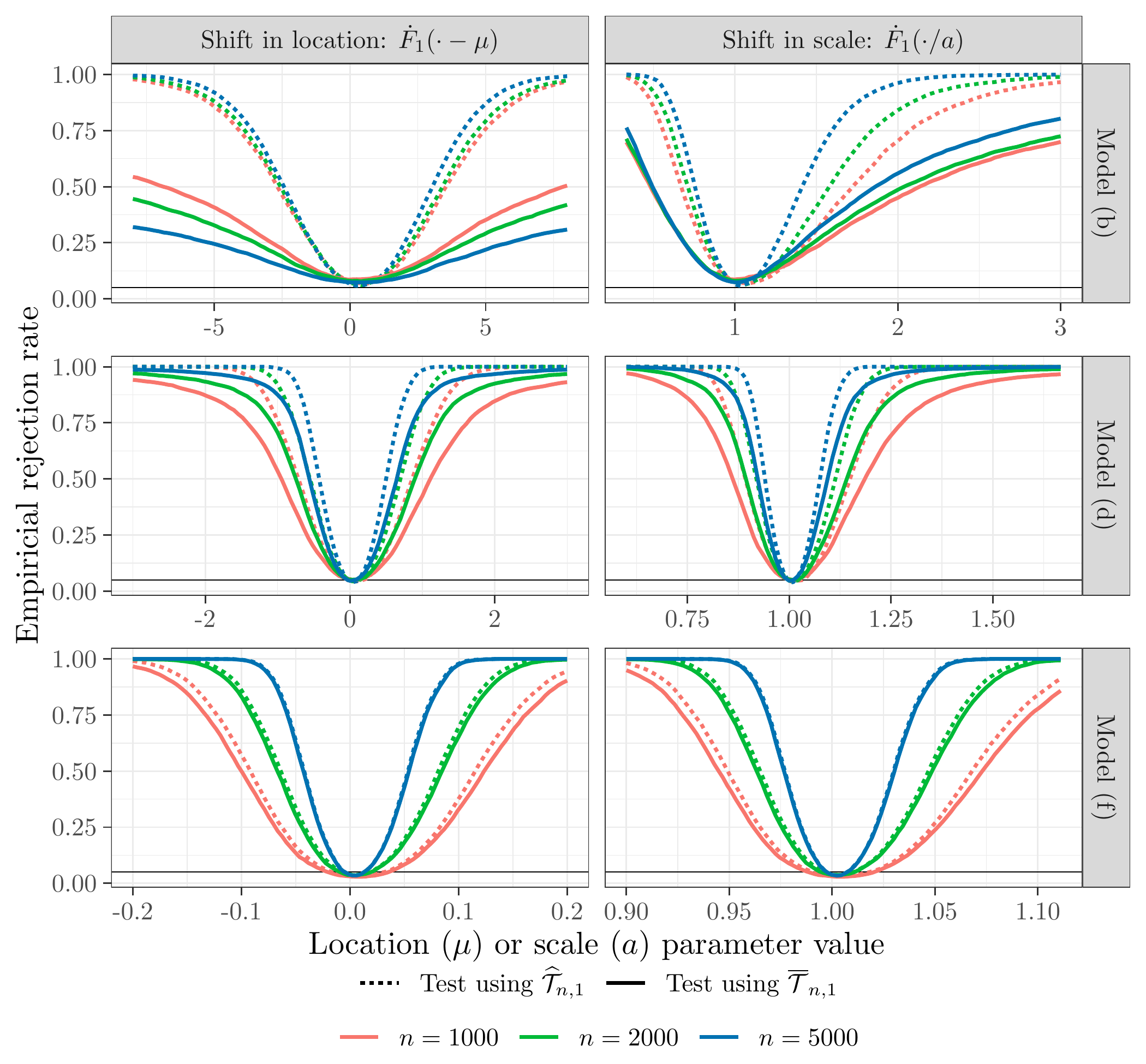}
	\caption{Empirical rejection rates under location ($\mu$) and scale ($a$) shifts. 
    Location shifts in Model~(b) preserve tail equivalence. 
    Lines are obtained by interpolation from 100 equispced points of $\mu$ and $a$.} 
\label{fig:sim_rejrates}
\end{figure}

%
%
%
We assess the empirical significance level and power for the test introduced in Section \ref{sec:predictive_tail} for testing tail equivalence via simulation. We generate $N = 5000$ datasets of size $n = 1000, 2000, 5000$ for the tail-equivalent models (b), (d) and (f). 
For each sample, the test statistics $\widehat{\mathcal{T}}_{n, \nu}$ and $\overline{\mathcal{T}}_{n, \nu}$ are computed with $\nu = 1$ and a posterior distribution obtained using the empirical-Bayes prior density $\pi_{d}(\gamma,\sigma)=\tfrac12 \mathrm{Beta}((\gamma+1)/2;2,2) \mathrm{Exp}(\sigma;\widehat\sigma_{d,n}^{(\mathrm{ML})})$, where $\mathrm{Beta}(\cdot;\alpha,\beta)$ is the beta density with shape parameters $\alpha,\beta>0$, $\mathrm{Exp}(\cdot;m)$ is the exponential density with mean $m$, and where $\widehat\sigma_{d,n}^{(\mathrm{ML})}$ is the ML scale estimate. This prior choice satisfies the conditions of Theorems \ref{theo:teststat} and \ref{theo:combined_tail_test}.
We use the same propensity-score estimators as in Section~\ref{sec:sim_EQTE}.
We use posterior means as estimators for the pooled shape and scale parameters  and set $\epsilon_n=\ess^{-2/5}$ to obtain the critical values associated to the nominal rejection rate of $\alpha = 0.05$.
See Section~E.4 in the Supplement for implementation details.
\begin{table}[t!]
    \small
    \centering
    \caption{Empirical rejection rate (\%) under $\mathcal{H}_0$}
    \begin{tabular}{c|cc|cc|cc}
        \hline
         & \multicolumn{2}{c}{Model (b)} & \multicolumn{2}{c}{Model (d)} & \multicolumn{2}{c}{Model (f)} \\
        \hline
        $n$ & $\widehat{\mathcal{T}}_{n, 1}$ & $\overline{\mathcal{T}}_{n, 1}$ & $\widehat{\mathcal{T}}_{n, 1}$ & $\overline{\mathcal{T}}_{n, 1}$ & $\widehat{\mathcal{T}}_{n, 1}$ & $\overline{\mathcal{T}}_{n, 1}$ \\
        \hline
        $1000$ & 7.7 [6.9, 8.4] & 8.6 [7.8, 9.4] & 4.6 [4.0, 5.1] & 5.3 [4.7, 5.9] & 3.3 [2.8, 3.8] & 3.1 [2.6, 3.6] \\ 
        $2000$ & 7.3 [6.5, 8.0] & 8.0 [7.3, 8.8] & 4.6 [4.0, 5.2] & 5.1 [4.5, 5.8] & 3.9 [3.3, 4.4] & 3.7 [3.2, 4.2] \\
        $5000$ & 6.6 [5.9, 7.3] & 7.4 [6.6, 8.1] & 4.2 [3.6, 4.8] & 4.6 [4.0, 5.2] & 3.8 [3.3, 4.3] & 3.8 [3.3, 4.3] \\
        \hline
    \end{tabular}

    \vspace{0.5em}

    \begin{minipage}{\linewidth}
    \footnotesize
        Empirical rejection rate in percentage with $95$\% Wald-type confidence intervals. 
        The type-I error probability is $5\%$).
    \end{minipage}

    \label{table:sim_rejrates}
\end{table}
The empirical rejection rates are shown in Table~\ref{table:sim_rejrates}. 
Across the models, the rejection rate of both tests is fairly close to the nominal rate.
Figure~\ref{fig:sim_rejrates} reports rejection rates after location or scale transformations of the treated outcome, with distributions $\dot F_1(\cdot-\mu)$ and $\dot F_1(\cdot/a)$, respectively.
The null hypothesis $\mathcal H_0$ of tail equivalence remains true for every fixed location shift with the heavy-tailed Model~\ref*{supp-sim_mod:heavy_tailed_tail_equiv}.
Empirical rejection rates then approximate the type I error probability. Percentage rates close to $5$\% are desired.
For larger shifts, our new proposed test statistic $\overline{\mathcal T}_{n,1}$ substantially reduces the  empirical rejection rates compared with the version $\widehat{\mathcal T}_{n,1}$, suggesting that the former should be preferred.
Such a substantial improvement becomes more pronounced as the sample size increases: the empirical rejection rate of  $\overline{\mathcal T}_{n,1}$ decreases, whereas that of $\widehat{\mathcal T}_{n,1}$ increases towards one, already at moderate location shifts.
The reduction reflects $S_n$ approaching zero and hence $\overline{\mathcal T}_{n,1}\approx \widetilde{\mathcal T}_{n,1}$ and the latter is not affected  by contribution of intermediate-quantile differences.
For fixed $n$, a positive $S_n$ retains sensitivity to sufficiently large location shifts.
With Models~(d) and (f), location shifts does not preserve tail equivalence, representing scenarios compatible with $\mathcal H_1$. Under the alternative hypothesis, Figure~\ref{fig:sim_rejrates} shows that for both test statistics exhibit very good empirical power, with the latter increasing as the sample size grows.

Scale changes with $a\ne1$ in all three models yield scenarios of not tail-equivalence. Also in  this setup, with Models~(d) and (f) the empirical power is very good for both test statistics, again with results improving as samples become larger. Under scale changes in the heavy-tailed model, the empirical power of the test statistic $\overline{\mathcal T}_{n,1}$ is lower than that of $\widehat{\mathcal T}_{n,1}$, suggesting that the latter should be preferred in this case. 
%
%
%
\section{Real data analsysis} \label{sec:application}
%
%
%
The economic burden of obesity is conventionally quantified through
mean expenditure contrasts \citep{finkelstein2009,trogden2012, kim2016, ward2021, cawley2021}. 
For insurers and public payers, understanding exceptionally high individual expenditures is  important \citep{venturini2008},  as expenditure is concentrated \citep{berk2001}, with the top one percent of the US civilian non-institutionalised population accounting for roughly a fifth of
aggregate spending and the top five percent for about half in 2018
\citep{AHRQ2021}. 
Mean expenditure contrasts alone do not establish whether obesity is associated with higher extreme quantiles or different rates of tail decay.
Existing studies concern different populations and modelling objectives \citep{venturini2008, jones2015, karlsson2024} and do not, by themselves, determine the appropriate tail regime for the present analysis. 

We focus on the Household Component of the Medical Expenditure Panel Survey (MEPS-HC), that is a nationally representative survey of the US civilian non-institutionalized population, collecting information on healthcare use, expenditure, and sociodemographic characteristics \citep{AHRQ2026}. 
We pool longitudinal Panels~14--23, covering outcome years
2010--2018, and restrict the analysis to males aged 18--64 with
normal weight ($18.5\leq\mathrm{BMI}<25$, $D=0$) or obesity
($\mathrm{BMI}\geq30$, $D=1$), where BMI stands for Body Mass Index. The overall sample is $n=24{,}194$
with $11{,}650$ of normal weight and $12{,}544$ with obesity.
The outcome is total annual expenditure from all payment sources
in the year of BMI measurement, expressed in 2019 dollars. The target population is the mixture of panel-specific eligible US civilian non-institutionalised populations, weighted by their survey-weighted sizes. We assume negligible differences in the relevant target distributions across
panels after inflation adjustment, see Section~F for more details.

%
%
%
\begin{figure}[t!]
	\centering
	\includegraphics[page=1,width=0.6\textwidth]{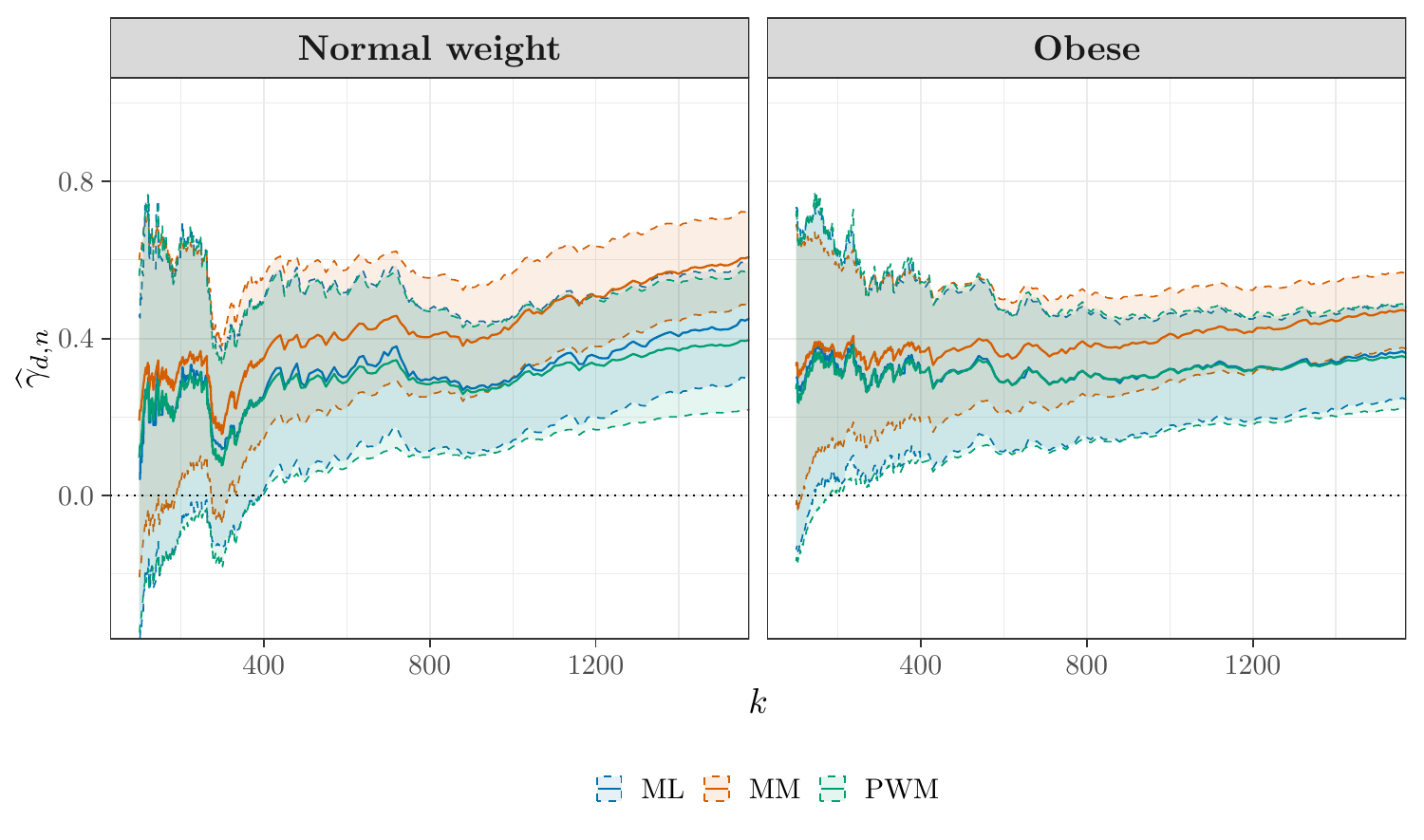}
\caption{
Point estimates (solid lines) for the ML, PWM and MM estimators against $k$, with covariate adjustment, and pointwise 95\% confidence intervals (dashed lines).}
\label{fig:app_obesity_trheshold_selection}
\end{figure}

The two groups are standardised by adjusting for the covariates:
age, race/ethnicity, educational degree, poverty category, employment status, insurance coverage status, marital status, census region, and calendar year, following previous studies \citep{trogden2012, kim2016, ward2021}. Some variables are not unambiguously antecedent; a
specification restricted to strictly antecedent covariates is reported in Section~F.8 of the Supplement. The corresponding propensity scores are estimated by survey-weighted logistic regression; the specification is given in Section~F.3 of the Supplement.
To account for the survey design --- for instance, minority groups are intentionally overrepresented in the MEPS-HC --- we multiply the longitudinal survey weights with the inverse propensity scores and normalised within each treatment arm;
see Section~B.4 of the Supplement for the theoretical justification.

We estimate $\difQ_Q(\tau)$ for $0.99\leq\tau<1$,
where $Y^{(1)}$ and $Y^{(0)}$ denote annual total health care expenditure under
obesity and under normal weight respectively, using the methods in Sections \ref{sec:freq_asymp}, \ref{sec:bayes_asymp}, which accommodate both light- and heavy-tailed distributions
under the stated regularity conditions.
We also estimate the Centered Quantiles Ratio (CQR) $\dot{Q}_{1}(\tau) / \dot{Q}_{0}(\tau) - 1$,
which allows for a unitless interpretation; see Lemma~C.17 and Corollary~D.6 in the Supplement for details. 
Finally, apply the procedure in Section~\ref{sec:predictive_tail} to test for tail equivalence. For the Bayesian approach, we use $\pi_{d}(\gamma,\sigma)\propto \mathrm{Beta}((\gamma+1)/2;2,2)/\sigma$.
This incorporates a prior belief that health expenditure is insurable, since its first moment is finite.

We first estimate the tail index for different threshold values to identify a stability region. The ML, PWM and MM estimate and the corresponding 95\% pointwise intervals are available in
Figure \ref{fig:app_obesity_trheshold_selection}, with covariate adjustments, and in Figure F.3, without covariate adjustments. 
For small to moderate values of $k$ there is not a significant difference between the estimates obtained with and without covariates adjustment.
The normal-weight estimates (right panels) exhibit an upward trend at larger $k$. 
We chose $k=800$ to select a working threshold for the subsequent analyses. Section~F.8 of the Supplement reports a sensitivity analysis to this choice.
Table~\ref{table:app_gamma} reports the estimates and related 95\% credible intervals, obtained with $k=800$. All the lower bounds of the intervals are positive, suggesting that annual total expenditure is heavy-tailed for both treatment arms. 
The intervals for $\dot{\gamma}_{1} - \dot{\gamma}_{0}$ all contain zero, suggesting that there is no evidence that obesity alters tail heaviness. 


\begin{table}[t!]
    \centering
    \caption{Estimated extreme value indices}
    \resizebox{\textwidth}{!}{\begin{tabular}{c|cccc}
        \hline
        & ML & PWM & MM & Bayes  \\
        \hline
        $\widehat{\gamma}_{0, n}$ & 0.29 [0.11, 0.48] & 0.28 [0.10, 0.47] & 0.40 [0.25, 0.55] & 0.30 [0.14, 0.51]  \\
        $\widehat{\gamma}_{1, n}$ & 0.31 [0.15, 0.47] & 0.31 [0.14, 0.48] & 0.38 [0.25, 0.52] & 0.32 [0.18, 0.50]  \\
        $\widehat{\gamma}_{1, n} - \widehat{\gamma}_{0, n}$ & 0.01 [-0.23, 0.26] & 0.02 [-0.23, 0.28] & -0.02 [-0.22, 0.18] & 0.01 [-0.24, 0.25]  \\
        \hline
    \end{tabular}}

    \vspace{0.5em}

    \begin{minipage}{\linewidth}
    \footnotesize{Point estimates and $95\%$-confidence and credible intervals, respectively, for $k = 800$, under covariate adjustment. 
    Point estimates for the Bayesian approach are the posterior median. 
    }\end{minipage}

    \label{table:app_gamma}
\end{table}

\begin{figure}[t!]
	\centering
	\david{\includegraphics[page=2,width=0.6\textwidth]{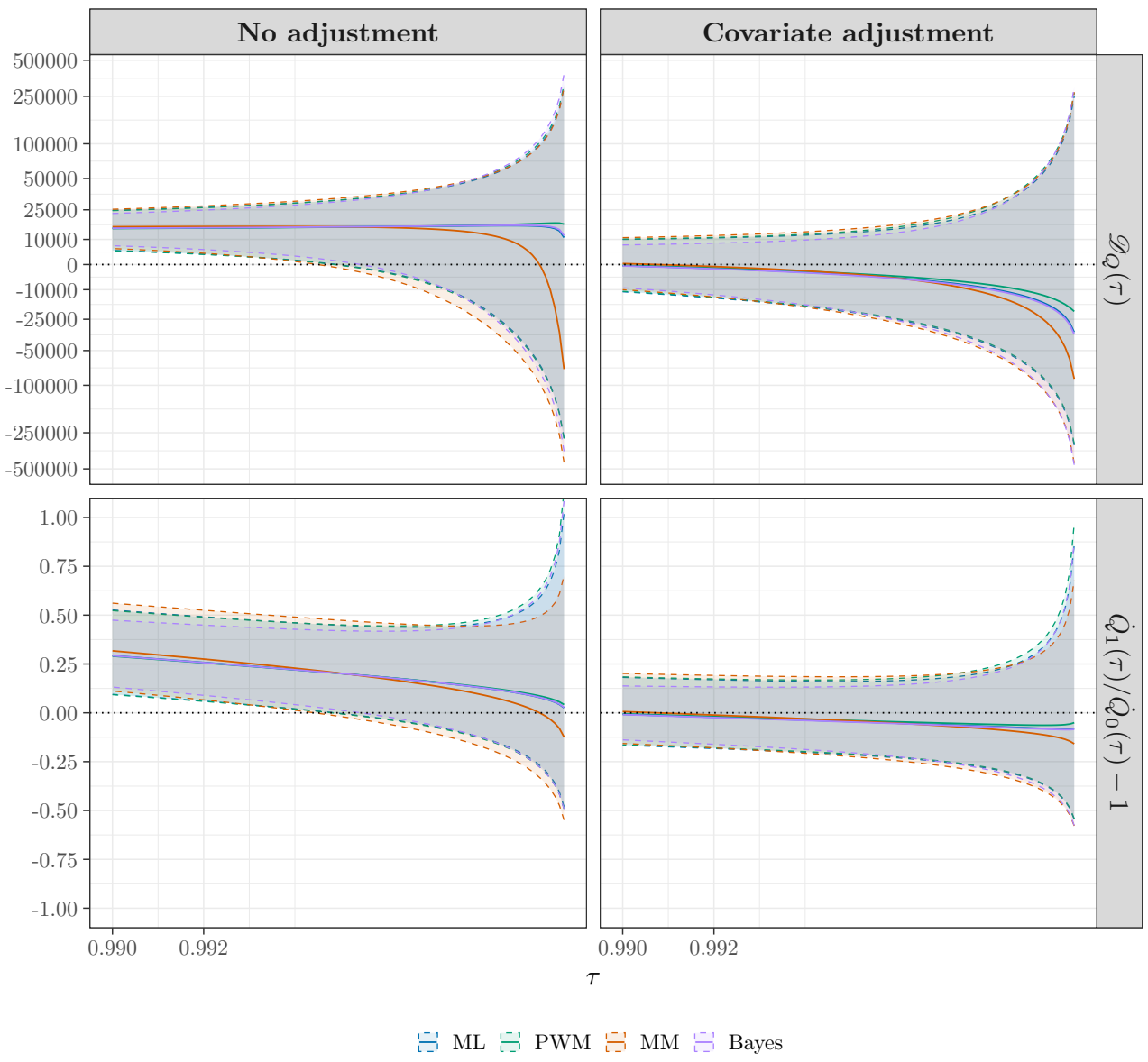}}
	\caption{Estimated EQTE (top row) and CQR (bottom row) against $\tau$, in solid lines with pointwise 95\% confidence and credible intervals in dashed lines, without (left) and with (right) covariate adjustment, obtained with $k=800$.}
\label{fig:app_obesity_EQTE}
\end{figure}

Figure~\ref{fig:app_obesity_EQTE} reports the estimated EQTE and CQR for $\tau \in \{0.9900, 0.9901, \ldots, 0.9999\}$, obtained with $k=800$ and without and with covariate adjustment.
Without adjustment, a pointwise significant difference is found for $\tau$ up to roughly $0.995$ with the precise cut-off depending on the method. For such $\tau$, the extreme quantiles for obese non-elderly US males are estimated to be around $25\%$ higher than for those of normal weight. At level $\tau = 0.99$, we significantly move from approximately $25$\% before adjustment to approximately $0$\% after adjustment.

Since the estimated EQTE and CQR assess quantile differences at individual
    levels $\tau$ only, we additionally compare the predictive tail
    distributions using the procedure in Section~\ref{sec:predictive_tail}
    with $k = 800$ and $\nu=1$ to test tail equivalence at the $5\%$ level. The implementation details are given in Section~F.7.
Without covariate adjustment, the test based on $\widehat{\mathcal{T}}_{n, 1}$ rejects ($p$-value = $0.01$) the null hypothesis of tail-equivalence, while the test based on $\overline{\mathcal{T}}_{n, 1}$ does not ($p$-value = $0.97$).
This outcome is consistent with a location discrepancy that need not imply failure of tail equivalence when the extreme value indeces are positive.
After adjustment, neither test rejects ($p$-value = $0.71$ and $0.47$, respectively) the tail-equivalence hypothesis, consistently with the smaller estimated extreme-quantile contrasts. 
The outcome reveals that covariate adjustment significantly attenuates the unadjusted upper-tail contrasts. Across values of $\tau$, adjusted contrasts are small relative to their uncertainty and all intervals include zero, although economically meaningful differences remain compatible with them.

These findings describe adjusted contrasts since unobserved
confounding and BMI measurement error remain possible.
Adjusted intervals still include zero under alternative
thresholds, reduced covariate sets, and adjustment for BMI
availability. Uncertainty quantification following the procedure
recommended by the Agency for Healthcare Research and Quality, yields the same conclusion, see Section~F.8 of the Supplement.

\bibliographystyle{chicago}
\bibliography{references_v1}
\end{document}